\documentclass[11pt]{amsart}
\usepackage[T1]{fontenc}
\usepackage{lmodern}
\usepackage[margin=1.08in]{geometry}
\usepackage{amssymb,graphicx}
\usepackage{flafter}
\usepackage[expansion=false]{microtype}
\usepackage[hidelinks]{hyperref}

\newtheorem{theorem}{Theorem}[section]
\newtheorem{proposition}[theorem]{Proposition}
\newtheorem{lemma}[theorem]{Lemma}
\newtheorem{corollary}[theorem]{Corollary}
\theoremstyle{definition}
\newtheorem{example}[theorem]{Example}
\theoremstyle{plain}
\newcommand{\C}{\mathbb C}
\newcommand{\R}{\mathbb R}
\newcommand{\U}{\mathbb U}
\newcommand{\area}{\operatorname{area}}
\newcommand{\diam}{\operatorname{diam}}
\newcommand{\dist}{\operatorname{dist}}
\newcommand{\conv}{\operatorname{conv}}
\newcommand{\Int}{\operatorname{int}}
\newcommand{\VEL}{\operatorname{VEL}}

\title[Infinite Delaunay triangulations]{Infinite Delaunay triangulations\\on prescribed planar domains}
\author{Rongyuan Du, Chang Li, Hao Yu}
\begin{document}
\begin{abstract}
Prescribe opposite-angle sums $0<\Delta_e\le\pi-\eta$, with $\eta>0$, on a locally finite triangulation of an open disk.
A full straight realization exists if and only if every vertex is flat and every finite closed subcomplex with an edge has positive excess.
If $D$ carries such a realization, so does $H$ precisely when the two domains are conformally equivalent.
The marked sites are unique up to M\"obius symmetries exactly on the plane, disks and half-planes.
Realizations on $H$ correspond to marked convex bodies with exposed ideal triangular faces, exterior dihedral angles $\pi-\Delta_e$ and nonisolated ideal points $S^2\setminus H$.
\end{abstract}
\maketitle
\vspace{-\baselineskip}

\section{Introduction}\label{sec:intro}

Which planar domains admit an infinite Delaunay triangulation with prescribed combinatorics and opposite-angle sums?
Rivin \cite[Conjecture~6.7, p.~263]{Rivin2003} conjectured that data realized on one simply connected domain can be realized on every such domain. He also conjectured uniqueness up to M\"obius symmetries of the domain.
His finite-excess criterion gives intrinsic Euclidean cone metrics and allows $\Delta_e=\pi$ \cite[Theorem~6.1]{Rivin2003}. Even a flat metric need not develop injectively.

Let $T$ be an infinite locally finite simplicial triangulation of an open disk with vertex set $V(T)$ and edge labels $\Delta_e$.
A \emph{full straight realization} of $(T,\Delta)$ is an orientation-preserving homeomorphism $f:|T|\to H\subseteq\C$, affine and nondegenerate on each closed face, for which the two angles opposite each edge $e$ sum to $\Delta_e$.
We call $H$ the \emph{carrier} and $f(v)$ the \emph{site} of $v$.

Every such realization satisfies vertex flatness and finite strict excess,
\begin{equation*}\tag{C1}\label{eq:intro:flat-excess}
\sum_{e\ni v}(\pi-\Delta_e)=2\pi,\qquad
\sum_{e\in E(A)}\Delta_e>\pi|A_2|
\end{equation*}
for each vertex $v$ and each finite closed subcomplex $A$ with an edge. Here $A_2$ and $E(A)$ are the faces and edges of $A$.
A uniform \emph{upper gap} means that for some $\eta>0$,
\begin{equation*}\tag{C2}\label{eq:intro:gaps}
0<\Delta_e\le\pi-\eta\qquad(e\in E(T)).
\end{equation*}

The primal graph is the $1$-skeleton of $T$. Its dual $\mathcal D$ has one vertex per face, with $e^*$ joining the two faces incident to $e$.
We call $\mathcal D$ VEL-parabolic (\emph{plane case}) if its vertex extremal length from one vertex to infinity is infinite, and VEL-hyperbolic (\emph{disk case}) otherwise (Section~\ref{sec:incidence}).
Let $\U$ be the unit disk and $S^1$ its boundary.
A \emph{frame} $(p,\xi)\in H\times S^1$ for an oriented edge $v_0v_1$ prescribes the \emph{anchor} $f(v_0)=p$ and the direction $(f(v_1)-p)/|f(v_1)-p|=\xi$.

\begin{theorem}[Classification of carriers]\label{thm:existence}
Assume \eqref{eq:intro:gaps}. A full straight realization of $(T,\Delta)$ exists if and only if \eqref{eq:intro:flat-excess} holds.
The VEL type of $\mathcal D$ then determines the carriers.
\begin{enumerate}
\item If $\mathcal D$ is VEL-parabolic, the only carrier is $\C$.
\item If $\mathcal D$ is VEL-hyperbolic, the carriers are precisely the nonempty simply connected domains $H\subsetneq\C$.
\end{enumerate}
On every carrier $H$ one may prescribe a frame for any oriented edge $v_0v_1$.
For $H\ne\C$ and fixed $p\in H$, the realizations with $f(v_0)=p$ form a compact space for vertexwise convergence. A compact connected subfamily realizes all directions of $f(v_1)-p$.
\end{theorem}

By the Riemann mapping theorem, data realized on $D$ under \eqref{eq:intro:gaps} transfer precisely to domains conformally equivalent to $D$.
Since \eqref{eq:intro:flat-excess}--\eqref{eq:intro:gaps} imply $\deg_T(v)\le2\pi/\eta$, simple random walk on the primal graph is recurrent in (i) and transient in (ii) (proof of Corollary~\ref{cor:complete-flat-realizations}).

Call a nonempty proper simply connected domain \emph{round} if it is a disk or half-plane and \emph{nonround} otherwise.
Write $G_\Omega$ for the M\"obius symmetries of $\Omega$ and $G_\Omega^\pm$ for all M\"obius and anti-M\"obius symmetries.
Thus $G_\C$ consists of orientation-preserving similarities.

\begin{corollary}[Rigidity and nonuniqueness]\label{thm:nonuniqueness}
Let $\Omega$ be a carrier in Theorem~\ref{thm:existence}.
The marked sites $(f(v))_{v\in V(T)}$ are unique up to $G_\Omega$ if and only if $\Omega=\C$ or $\Omega$ is round.

If $\Omega$ is nonround, fix $v_0\in V(T)$ and $p\in\Omega$.
Among realizations with $f(v_0)=p$, the unmarked site sets represent continuum many $G_\Omega^\pm$-orbits.
\end{corollary}

Without the uniform upper gap, transfer can fail even from a triangle to a disk.

\begin{theorem}\label{thm:nonexistence}
There is an infinite simplicial disk triangulation $T$ of bounded degree with VEL-parabolic dual graph and recurrent simple random walk on the primal graph.
For some labels in $(0,\pi)$ satisfying \eqref{eq:intro:flat-excess}, $T$ has a full straight realization on a bounded open triangle.
These labels have positive infimum and supremum $\pi$.

For every labeling of this same $T$, any carrier is an intersection of at most three open half-planes.
Thus every bounded carrier is a triangle, and no labeling admits a disk carrier.
\end{theorem}

To prove Theorem~\ref{thm:existence} we fill $\U$ or, after rescaling, $\C$ with a locally finite circle pattern.
The common chords bound triangles, and vertex flatness makes the chord map a local homeomorphism.
We lift segments to prove surjectivity. An incomplete lift would cross infinitely many edges, but local finiteness and a segment estimate bound their total exterior angle, contradicting \eqref{eq:intro:gaps}.

To pass from $\U$ to an analytic Jordan domain, we vary the circumradii while preserving $\Delta$.
A discrete Stokes formula turns tangent matching up to rotation into a fixed point equation. Flux estimates make the operator compact.
Each fixed point gives a full realization, so radius comparison supplies the bounds for Leray--Schauder degree.
We exhaust an arbitrary proper simply connected domain by analytic Jordan domains.
Extremal length keeps the limiting sites locally finite throughout the domain, so lifting segments again gives surjectivity.

Rivin projected finite convex ideal polyhedra to planar triangulations \cite[\S1, Theorem~1.1]{Rivin1994} and proved rigidity for fixed combinatorics and dihedral angles \cite{Rivin1996}.
Ge--Yu--Zhou \cite[Definitions~2.12--2.13 and Theorem~1.9]{GYZ2026v5} prove rigidity for convex hulls of isolated ideal vertices lying on one side of a circle and accumulating exactly on it.
For a single accumulation point they assume bounded face degree, exterior angles bounded away from zero and exterior angle sums uniformly above $2\pi$ on nonfacial simple dual cycles.
Ge--Jia--Yu--Zhou \cite[Remark~1.6 and \S6.3]{GJYZ2026v2} give two infinite trivalent hyperbolic polyhedra with the same combinatorics and dihedral angles. Their boundary planes accumulate on a circle and an ellipse, respectively.

\emph{For fixed combinatorics and dihedral angles, which accumulation sets of ideal vertices can occur on the sphere at infinity?
When do the accumulation set and the position of one vertex determine the body up to congruence?}

Let $\varnothing\ne A\subsetneq S^2$ be compact.
Project stereographically from $\infty\in A$ to $\C$ and put $\Omega=S^2\setminus A$.
For a closed convex body $K$ in the closed Klein ball, write $E=K\cap S^2$ for its \emph{ideal trace} and $Z$ for the isolated points of $E$.
We require $E\setminus Z=A$ and a locally finite triangulation of $(\partial K\cap\mathbb H^3)\cup Z$ by closed exposed ideal triangles with vertex set $Z$.
Mark the triangles by $T$ so that projection preserves orientation and the exterior dihedral angle at $e$ is $\pi-\Delta_e$.
Write $\operatorname{acc}Z$ for the accumulation set of $Z$ in $S^2$.
Convex hulls are taken in Klein coordinates, and congruence allows all hyperbolic isometries.

\filbreak
\begin{theorem}[Ideal boundaries and planar carriers]\label{thm:prescribed-ideal-accumulation}
Assume \eqref{eq:intro:gaps}.
Projecting the vertices from $\infty$ and extending affinely over each face of $T$ gives a bijection between these marked bodies and full straight realizations of $(T,\Delta)$ on $\Omega=S^2\setminus A$.
For $Z_f=f(V(T))$, the inverse sends $f$ to $K_f=\conv(A\cup Z_f)$ with marking $f|_{V(T)}$.
The sites satisfy $\operatorname{acc}Z_f=\partial A$, and
\begin{equation*}
 K_f=\overline{\conv Z_f}\quad\Longleftrightarrow\quad A=\operatorname{acc}Z_f\quad\Longleftrightarrow\quad \Int A=\varnothing .
\end{equation*}

A marked body with $E\setminus Z=A$ exists if and only if \eqref{eq:intro:flat-excess} holds and either
\begin{enumerate}
\item $A$ is a singleton and $\mathcal D$ is VEL-parabolic, or
\item $A$ is a nondegenerate continuum with connected complement and $\mathcal D$ is VEL-hyperbolic.
\end{enumerate}

In case (ii) under \eqref{eq:intro:flat-excess}, fix $v_0\in V(T)$ and $p\in\Omega$.
The underlying bodies $K_f$ with $f(v_0)=p$ form a compact family in the Euclidean Hausdorff metric on the closed ball.
For each compact $L\subset\mathbb H^3$, only finitely many faces of $T$ have a supporting plane meeting $L$ for some such $f$.
If $\Omega$ is nonround, there is a nonempty compact connected subfamily in which every nonempty relatively open subset meets continuum many congruence classes.
\end{theorem}

\begin{figure}[!htbp]
\centering
\includegraphics[clip,scale=.89]{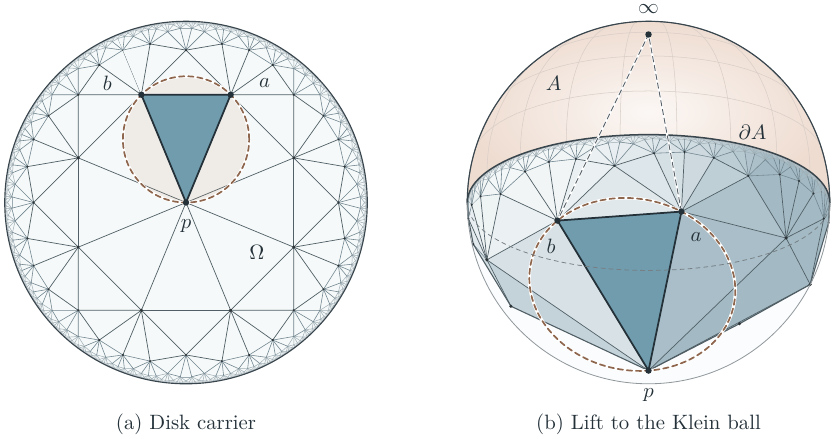}
\caption{An empty circumdisk and the lifted face $[p,a,b]$ (finite patch).}
\label{fig:ideal-trace}
\end{figure}

For each $A$ that occurs, the body is unique up to congruence exactly when $A$ is a singleton or a closed round disk (Corollary~\ref{thm:nonuniqueness} and Section~\ref{sec:ideal-hulls}).
In Figure~\ref{fig:ideal-trace}, $A$ is a closed hemisphere and $\operatorname{acc}Z$ its equator.
Given the equator, the anchor $p$ determines which open hemisphere the triangles fill.

\begin{corollary}[Accumulation sets and rigidity]\label{cor:ideal-accumulation}
Fix $(T,\Delta)$ satisfying \eqref{eq:intro:flat-excess}--\eqref{eq:intro:gaps} and $v_0\in V(T)$.
Let $\varnothing\ne\Gamma\subsetneq S^2$ be compact, choose $\infty\in\Gamma$ and fix $p\in S^2\setminus\Gamma$.
Write $\Omega_p$ for the component of $S^2\setminus\Gamma$ containing $p$.
Consider the bodies of Theorem~\ref{thm:prescribed-ideal-accumulation} with $\operatorname{acc}Z=\Gamma$ and $v_0$ at $p$, allowing $A$ to vary.
Their projected triangles fill $\Omega_p$, so $A=S^2\setminus\Omega_p$.

In the plane case such a body exists if and only if $\Gamma$ is a singleton.
In the disk case it exists if and only if $\Gamma$ is a nondegenerate continuum and $\partial_{S^2}\Omega_p=\Gamma$.
When such bodies exist, there is one congruence class if $\Gamma$ is a singleton or a circle, and continuum many otherwise.

Such a body satisfies $K=\overline{\conv Z}$ if and only if $S^2\setminus\Gamma$ is connected.
In the disk case the possible sets $\operatorname{acc}Z$ for these hulls are precisely the nondegenerate continua with empty interior and connected complement. Each occurs in continuum many congruence classes for every $p\notin\Gamma$.
\end{corollary}

\section{Empty circumdisks and shared chords}\label{sec:circle-geometry}

We estimate the sum of exterior angles along a segment to prove that the circumdisks lie in the carrier
and that the chord map is onto.

\begin{lemma}\label{lem:realization-consequences}
Every full straight realization satisfies \eqref{eq:intro:flat-excess}.
\end{lemma}

\begin{proof}
Include all edges, even diagonals with $\Delta_e=\pi$.
At a vertex $v$ of degree $m$, the incident faces contribute $2\pi$ at $v$, leaving $\sum_{e\ni v}\Delta_e=(m-2)\pi$ at the other corners.
For a finite closed subcomplex $A$ with an edge, canceling its face angles leaves only contributions from outside $A$,
\begin{equation}\label{eq:obstruction:excess}
\sum_{e\in E(A)}\Delta_e-\pi|A_2|=\sum_{F\notin A_2}\ \sum_{e\in E(A)\cap E(F)}\alpha_{F,e}>0 ,
\end{equation}
where $\alpha_{F,e}$ is the angle opposite $e$ in $F$.
If the right side were an empty sum, $A$ would contain both faces at each of its edges, hence all faces by dual connectivity.
\end{proof}

A graph path \emph{escapes} if it eventually leaves every finite vertex set.
Each crossing of $e$ by a dual path contributes exterior angle $\pi-\Delta_e$.
Piecewise linear (PL) means affine on each closed face of the given triangulation.

The segment estimate needs only an orientation-preserving local PL homeomorphism.
Suppose a segment of length $L$ has a lift avoiding vertices and crossing $e_1,\ldots,e_N$ transversely, $N\ge1$.
Group the opposite angles by face. The first and last contribute $\alpha_-,\alpha_+$ opposite $e_1,e_N$.
In each intervening face $F_i$ the two opposite angles sum to $\pi-\gamma_i$, with $\gamma_i$ the angle at the common vertex $v_i$ of $e_i,e_{i+1}$ (Figure~\ref{fig:crossed-sectors}(a)).
For $a>0$ let $I_a$ index the corners $v_i$ whose images lie within distance $a$ of the segment.
For $i\notin I_a$, the polar angle about the image of $v_i$ changes by $\gamma_i$ in $F_i$ at speed at most $1/a$. Summing gives
\begin{equation}\label{eq:finite-segment-crossing}
 \sum_{j=1}^N(\pi-\Delta_{e_j})=\pi-\alpha_--\alpha_++\sum_{i=1}^{N-1}\gamma_i
 \le\pi+\sum_{i\in I_a}\gamma_i+L/a.
\end{equation}

Now fix a full straight realization $g:|T|\to H$ with $0<\Delta_e<\pi$, write $p_v=g(v)$ and identify faces with their images.
Let $C_F=\overline B(c_F,\rho_F)$ be the closed circumdisk of $F$.
Let $h:H\to\R$ interpolate $|p_v|^2$ affinely on each face and $L_F:\C\to\R$ extend $h|_F$ affinely.

\begin{lemma}\label{lem:source-circumdisks}
Suppose all face angles of the full realization $g$ are at most $\pi-\varepsilon_0$ for some $\varepsilon_0>0$.
All open circumdisks lie in $H$ if and only if every escaping dual path has infinite exterior angle sum.
Under either condition each $C_F$ lies compactly in $H$ and contains exactly the three sites of $F$.
The disks are then locally finite in $H$ and $L_F\le h$ there for every $F$.
The upper gap \eqref{eq:intro:gaps} implies all these conclusions.
\end{lemma}

\begin{proof}
By affine interpolation, $L_F(z)=|z|^2+\rho_F^2-|z-c_F|^2$.
Let $e$ of length $\ell_e$ separate $F,G$, with opposite angles $\alpha,\alpha'$. For the unit normal $n$ from $F$ to $G$ we have
\begin{equation}\label{eq:circles-jump}\nabla L_G-\nabla L_F=2(c_G-c_F)=\ell_e(\cot\alpha+\cot\alpha')n,\qquad \cot\alpha+\cot\alpha'=\frac{\sin\Delta_e}{\sin\alpha\sin\alpha'}>0 .\end{equation}
Along a transverse segment avoiding the sites, the slope of $h$ increases at each crossing. By approximation, $h$ is convex along every segment in $H$.

\emph{First exit.} Suppose $q\in\Int C_F\setminus H$. The segment from $y\in\Int F$ to $q$ first leaves $H$ at some $p$.
Since $h=L_F$ near $y$ and $[y,p]\subset\Int C_F$, convexity gives $h(z)-|z|^2\ge L_F(z)-|z|^2\ge\varepsilon>0$ on $[y,p)$.
Thus $[y,p)$ misses all sites and crosses edges transversely.
At a crossing $z$ of $vw$, linear interpolation gives $|p_v-z|\,|p_w-z|=h(z)-|z|^2\ge\varepsilon$.
Thus every crossed edge has length at least $d=2\sqrt\varepsilon$.
Since $p\notin H$, the crossed faces form an escaping dual path.

Choose $0<a<d\sin(\varepsilon_0/2)$ and take a tail shorter than $a$.
On each finite prefix, $p_{v_i}\in B(p,2a)$ for $i\in I_a$.
On $e_i,e_{i+1}$ join the points at distance $d$ from $p_{v_i}$. The base is $d\cos(\gamma_i/2)>a$ from this corner (Figure~\ref{fig:crossed-sectors}(b)), so $F_i$ contains the sector of radius $a$.
The sectors have disjoint interiors in $B(p,3a)$, so comparing areas gives $\sum_{i\in I_a}\gamma_i\le18\pi$ (Figure~\ref{fig:crossed-sectors}(c)).
By \eqref{eq:finite-segment-crossing} every prefix has exterior angle sum at most $19\pi+1$.

\begin{figure}[!htbp]
\centering
\includegraphics[clip]{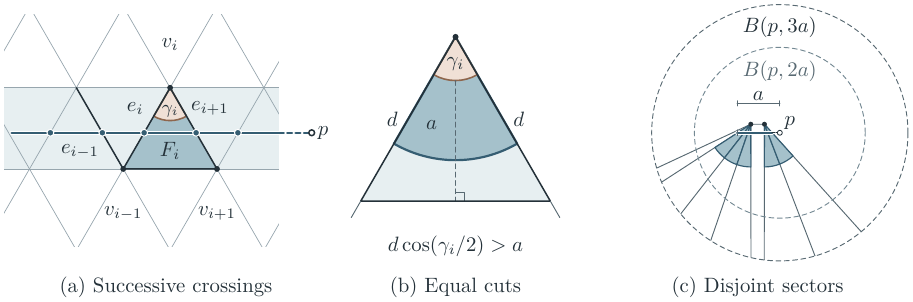}
\caption{Disjoint sectors near a hypothetical first exit.}
\label{fig:crossed-sectors}
\end{figure}

\emph{Containment and support.} Suppose the open disks lie in $H$.
Every $z\in\partial C_F$ except the three sites lies beyond some side of $F$.
For the face $G$ across that side, \eqref{eq:circles-jump} gives $L_G(z)>L_F(z)=|z|^2$, so $z\in\Int C_G\subset H$.
Thus $C_F\Subset H$.
Convexity along segments from $\Int F$ gives $h\ge L_F$ on $C_F$. No site lies in $\Int C_F$, where $L_F(z)>|z|^2$.
A fourth boundary site would lie in a neighboring open disk.
Thus $L_F\le h$ at all sites, strictly off $F$, and throughout $H$ by interpolation.

\emph{Local finiteness.} Fix a compact $K\subset H$ and $\delta>0$ with $K^\delta=\{z:\dist(z,K)\le\delta\}\Subset H$.
For $x\in K\cap C_F$, $L_F(x)\ge0$ and $\nabla L_F=2c_F$ give $2\delta|c_F|\le\sup_{\overline B(x,\delta)}L_F\le\sup_{K^\delta}h$.
The radii are bounded too, since $\rho_F\le|p_v-c_F|$ at any fixed site.
For the largest angle $\alpha_{\max}$ of $F$, the midpoint of the opposite side lies at depth $\rho_F(1-|\cos\alpha_{\max}|)\ge b_{\varepsilon_0}\rho_F$ in $C_F$ since $\pi/3\le\alpha_{\max}\le\pi-\varepsilon_0$.
If $2\rho_F\le\delta$ the midpoint lies in $K^\delta$. Otherwise it stays at least $b_{\varepsilon_0}\delta/2$ from $H^c$.
The midpoints thus lie in a common compact subset of $H$, which meets only finitely many faces.

\emph{Escaping paths.} Suppose the open circumdisks lie in $H$ and an escaping dual path has summable exterior angles.
Then $\Delta_e\to\pi$ along the path, so eventually $\alpha,\alpha'\in[\varepsilon_0/2,\pi-\varepsilon_0/2]$.
Since adjacent circles share a site, \eqref{eq:circles-jump} and the sine law give
\begin{equation*}
 |\rho_G-\rho_F|\le|c_G-c_F|=\rho_F\frac{\sin\Delta_e}{\sin\alpha'}
 \le C_{\varepsilon_0}\rho_F(\pi-\Delta_e).
\end{equation*}
Choose a tail starting at $F_0$ with $C_{\varepsilon_0}\sum(\pi-\Delta_e)<1/3$.
On a finite prefix with largest radius $M$, $\sum|c_G-c_F|\le M/3$. Each center is within $M/3$ of $c_{F_0}$ and each radius at least $2M/3$.
Every disk on the tail thus contains $c_{F_0}\in H$, contrary to local finiteness.
Under \eqref{eq:intro:gaps}, the face angles are at most $\pi-\eta$ and each crossing contributes at least $\eta$.
\end{proof}

\phantomsection\label{par:covered-chords}\emph{Covered arcs and chords.}
Consider bounded disks of positive radius indexed by the vertices of a trivalent graph. Call the family \emph{locally compatible} if adjacent circles meet transversely with angle $\pi-\Delta_e$ between their outward normals and the arcs covered by the three neighboring open disks partition each circle up to endpoints.
Joining the three endpoints on $\partial C_F$ gives a chord triangle $Q_F$.
For an orientation-preserving local PL homeomorphism with $0<\Delta_e<\pi$, the inscribed angle theorem places the third vertex of each adjacent triangle outside the other's circumdisk.
Each neighboring disk thus covers the arc missing the third site, giving local compatibility and $Q_F=F$.

\begin{figure}[!htbp]
	\centering
	\includegraphics[clip]{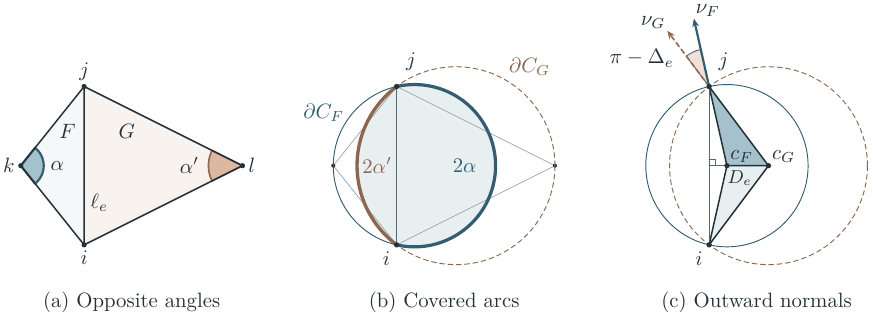}
	\caption{Circumdisks with centers on the same side of the common chord.}
	\label{fig:angle-circles}
\end{figure}

Conversely, let adjacent locally compatible disks $C_F,C_G$ share a chord $ij$ of length $\ell_e$.
Write $k,l$ for the third vertices of $Q_F,Q_G$, respectively, and $D_e=|c_G-c_F|$.
The angles $\alpha,\alpha'$ at $k,l$ are half the angular lengths of the covered arcs. Since the line of centers bisects both arcs, $\alpha,\alpha'$ equal the angles at $c_F,c_G$ in $[i,c_F,c_G]$ (Figure~\ref{fig:angle-circles}).
The angle at $i$ is $\pi-\Delta_e$, so $\alpha+\alpha'=\Delta_e$.
If the endpoints are consistently indexed by vertices of $T$ in positive cyclic order on each circle, the triangles are positively oriented on opposite sides of each shared chord.
Under vertex flatness their angles at each vertex of degree $m$ sum to $m\pi-\sum_{e\ni v}\Delta_e=2\pi$, so the chord map is a local PL homeomorphism.

\section{Circle patterns and reference realizations}\label{sec:reference}

Under \eqref{eq:intro:gaps} the circumcircles of a full realization form an embedded pattern.
If the pattern fills $\C$ or $\U$, do its chord triangles fill the same domain?

\subsection{Incidence cells and the type of the carrier}\label{sec:incidence}

Join each dual vertex $F$ to its three primal vertices to form the incidence quadrangulation.
In a circle pattern $F$ represents a center $o_F$, ideal for a horocycle.
Each primal vertex corresponds to a dual face whose circles meet at a \emph{face point}.
A dual edge gives a \emph{kite} joining its centers to the two circle intersections, one face point on either side.
The center diagonal divides it into two positively oriented nondegenerate triangles.

\begin{lemma}\label{lem:local-stars}
Consider embedded kites in $X=\mathbb E^2$ or $\mathbb H^2$ with exterior angles at least $\eta>0$.
For a finite interior center $o_F$ of radius $r_F>0$ with complete star, intersect its closed star of kites with $\overline B_X(o_F,r_F)$ to obtain the \emph{clipped star} $S_F$.
Each kite lies in the union of its two disks, $\sum_F\mathbf1_{S_F}\le2$ a.e., and
\begin{equation*}
 \overline B_X(o_F,\kappa_0r_F)\subset\ker S_F,\qquad
 \kappa_0=\sin\min\{\eta,\pi/2\}.
\end{equation*}
The kernel $\ker S_F$ consists of points joined to every point of $S_F$ by a geodesic segment in $S_F$.
Ideal neighbors are allowed.
\end{lemma}

\begin{proof}
For finite centers, join both face points to a point on the center diagonal in both disks.
Convexity gives the covering, also for horodisks by passage to the limit.
Disjoint kite interiors give the multiplicity bound.

A boundary edge of the star that enters the open disk makes an acute angle $\pi-\Delta_e\ge\eta$ with the inward radius at its face point.
Its line is at distance $r_F\sin\Delta_e$ in the plane or $\operatorname{arsinh}(\sinh r_F\sin\Delta_e)$ in $\mathbb H^2$ from $o_F$, hence at least $\kappa_0r_F$.
A generic segment from $\Int S_F$ to the open central ball stays in the disk and cannot exit the star across such a line, since the ball lies on its inward side.
Take limits for boundary endpoints.
\end{proof}

\phantomsection\label{par:cell-embedding}\emph{Embedding observation.}
On a locally finite triangulated open disk, a straight or geodesic development with complete positive fans (one positive turn per vertex) is a local homeomorphism.
Disjoint triangle interiors imply injectivity, since overlapping sheets would meet off the edges.
Hence the triangles are locally finite in the image.
Disjoint interiors persist under nondegenerate convergence on finite subcomplexes, since an interior overlap would survive small perturbations.

\begin{lemma}\label{lem:actual-incidence}
Under the angle and containment hypotheses of Lemma~\ref{lem:source-circumdisks}, the circumcircles and sites form an embedded Euclidean ideal pattern with labels $\Delta$ \cite[Definitions~2.4, 2.7 and 2.9]{GYZ2026v5}.
The kites are locally finite and fill $H$.
The Voronoi cell of each site $p_v$ is a polygon with the incident circumcenters as vertices.
Joining each site to these vertices gives triangles $[p_v,c_F,c_G]$ with disjoint interiors.
\end{lemma}

\begin{proof}
The neighbors surround $p_v$, so their Voronoi half-planes bound a polygon $P_v$.
For each edge $vw$, strict emptiness places both incident circumcenters on the corresponding side of $P_v$.
They are distinct by \eqref{eq:circles-jump}. Each lies on a bisector for a third site, so they are the endpoints.
The remaining Voronoi inequalities hold at these vertices by emptiness and throughout $P_v$ by convexity.

Across each common side the two fan triangles form a kite with angle $\pi-\Delta_e$ at each face point.
The polygons meet along full sides and their angles at $c_F$ supplement those of $F$, so their union is open.
As in Lemma~\ref{lem:local-stars}, the two disks cover each kite by convexity.
Each disk occurs in three kites. Local finiteness of the disks thus makes the union closed in $H$, hence equal to $H$.
A second point common to the circles through $p_v$ would put all vertices of $P_v$ on one perpendicular bisector.
\end{proof}

\emph{Local angle formulas.}
For adjacent locally compatible disks $C_F,C_G$ as in Figure~\ref{fig:angle-circles}, write $\Delta=\Delta_e$ and $x=\log(\rho_G/\rho_F)$.
The sine law in $[i,c_F,c_G]$ gives $e^x=\sin\alpha/\sin\alpha'$ and hence $1+e^{x+i\Delta}=(D_e/\rho_F)e^{i\alpha}$.
Thus $\alpha=A_\Delta(x):=\operatorname{Arg}(1+e^{x+i\Delta})$ and $\alpha'=A_\Delta(-x)=\Delta-\alpha$.
Differentiating $x=\log(\sin\alpha/\sin\alpha')$ at fixed $\Delta$ and using the altitude $\ell_e/2$ gives the dual and primal weights
\begin{equation*} a_e:=a_\Delta(x)=A'_\Delta(x)=\frac{1}{\cot\alpha+\cot\alpha'}=\frac{\ell_e}{2D_e},\qquad w_e:=\frac{D_e}{\ell_e}=\frac1{2a_e}.\end{equation*}

Since $a_\Delta(x)=\sin\Delta/[2(\cosh x+\cos\Delta)]$ decreases with $|x|$, under \eqref{eq:intro:gaps} we have $a_e\le\tfrac12\cot(\eta/2)$ and $w_e\ge\tan(\eta/2)$.

The ray from $c_F$ through $c_G$ bisects the arc of $\partial C_F$ covered by $C_G$.
Since the arc misses the third site of $Q_F$, $c_G-c_F=D_en_{F,e}$ even for a major arc, with $n_{F,e}$ the outward unit normal along $e$.
Balancing normals weighted by side length gives harmonicity of the centers,
\begin{equation}\label{eq:en:center-harmonic}\sum_{G\sim F}a_e(c_G-c_F)=\tfrac12\sum_{e\subset Q_F}\ell_e n_{F,e}=0.\end{equation}

\begin{lemma}\label{lem:mobius-chord}
Suppose a full realization on $H$ has $0<\Delta_e<\pi$ and locally finite closed circumdisks compactly contained in $H$.
For any M\"obius map $M$ without pole in $H$, joining the image sites by chords gives a full realization on $M(H)$ with the same labels.
This transport is bicontinuous for vertexwise convergence.
\end{lemma}
\begin{proof}
Since the pole misses every closed disk, $M$ preserves bounded sides, covered arcs, cyclic orders and intersection angles.
The \hyperref[par:covered-chords]{chord map} is therefore a local homeomorphism with unchanged labels.
The locally finite image disks contain the new triangles, so the chord map is proper.
The covering has one sheet since $M(H)$ is simply connected.
Applying $M$ and $M^{-1}$ at the vertices gives bicontinuity.
\end{proof}

For a finite nonempty vertex set $W$ of an infinite connected locally finite graph $G$, define \emph{vertex extremal length} (VEL) by
\begin{equation*}
 \VEL(W,\infty)=\sup_{0<\sum a^2<\infty}
 \frac{\inf_{\gamma:W\to\infty}\bigl(\sum_\gamma a\bigr)^2}{\sum_{v\in V(G)}a(v)^2}.
\end{equation*}
Here $a:V(G)\to[0,\infty)$ and $\gamma$ ranges over escaping paths from $W$. Count every visit in $\sum_\gamma a$.
Erasing loops preserves the infimum.
We call $G$ VEL-parabolic if $\VEL(W,\infty)=\infty$, VEL-hyperbolic otherwise.
The type is independent of $W$. For $\sum a^2=1$, prepending a fixed walk through all vertices of both starting sets adds a uniformly bounded length.

\begin{theorem}\label{thm:source-type}
Let $H$ be the union of the closed kites of an embedded Euclidean circle pattern on the incidence quadrangulation of $T$.
Assume complete stars and positive nondegenerate kites with disjoint interiors. Suppose the exterior angles $\pi-\Delta_e\in[\eta,\pi)$, $\eta>0$, sum to $2\pi$ at each face point.
Then $\mathcal D$ is VEL-parabolic exactly when $H=\C$.
This includes full realizations under \eqref{eq:intro:gaps}.
\end{theorem}
\begin{proof}
By the \hyperref[par:cell-embedding]{embedding observation}, $H$ is open and the kites are locally finite in it.
Simpliciality and circular links make the dual strongly regular and trivalent.
Lemma~\ref{lem:local-stars} gives condition (1) of B\"ucking's type criterion \cite[Corollary~5.12]{Bucking2019}.
Her Lemmas~5.1 and~5.4 give (2) and (3) with $\alpha_0=\min\{\eta,\pi/2\}$.
Thus $\mathcal D$ is VEL-parabolic exactly when the kites are locally finite in $\C$, equivalently $H=\C$ since their union is then closed.
For straight realizations apply Lemma~\ref{lem:actual-incidence}.
\end{proof}

\subsection{Comparison and disk rigidity}\label{sec:rigidity}

B\"ucking proved rigidity for locally finite embedded circle patterns whose kites fill the disk \cite[Theorem~1.1]{Bucking2019}.
For straight realizations on $\U$, strict convexity lets us compare radii without \eqref{eq:intro:gaps}.

\begin{lemma}\label{lem:convex-boundary}
In a full realization on a bounded convex domain $H$ with $0<\Delta_e<\pi$, the sites accumulate throughout $\partial H$ exactly when all open circumdisks lie in $H$, equivalently when every $C_F\Subset H$.
Strict convexity guarantees all three properties.
\end{lemma}
\begin{proof}
Along a segment in $H$ leaving $F$ across a side, the positive slope jump \eqref{eq:circles-jump} gives $h>L_F$ beyond that side, hence strict emptiness.
Boundary accumulation therefore prevents open circumdisks from meeting $\partial H$.
Conversely, if the open disks lie in $H$, the same slope jump puts $\partial C_F$ except for the three sites inside neighboring open disks. Thus $C_F\Subset H$.
For $z=\sum_i\lambda_i p_i$ in a face $F$ with barycentric coordinates $\lambda_i$,
\begin{equation*}
 \min_i|p_i-z|^2\le\sum_i\lambda_i|p_i-z|^2
 =\rho_F^2-|z-c_F|^2
 \le\diam(H)\dist(z,\partial H),
\end{equation*}
since $2\rho_F\le\diam(H)$ and $\rho_F-|z-c_F|\le\dist(z,\partial H)$.
Thus sites accumulate throughout $\partial H$.

For strictly convex $H$, a supporting line at $z\in\partial H$ meets $\overline H$ only at $z$.
As $x\to z$ inside $H$, a vertex of its face no farther from the line than $x$ must approach $z$ by compactness.
\end{proof}

\begin{lemma}\label{lem:circle-cap}
In $\U$ with metric $2|dz|/(1-|z|^2)$ put $u=\log\tanh(h/2)$ for a circle of hyperbolic radius $h$.
For a neighbor across an edge of label $0<\Delta<\pi$ define $v$ similarly, taking $v=0$ for a horocycle.
After moving the first hyperbolic center to zero, let $\Phi_\Delta(u,v)$ be half the angular length of the covered arc.
Then
\begin{align}
 \Phi_\Delta(u,v)&=A_\Delta(v-u)-A_\Delta(v+u),\label{eq:circles-cap}\\
 \partial_2\Phi_\Delta&\ge0,\qquad (\partial_1+\partial_2)\Phi_\Delta=-2a_\Delta(v+u)<0.\label{eq:circles-cap-derivatives}
\end{align}
If three covered arcs with labels $\Delta_e\le\pi-\eta$ partition the circle, its original Euclidean center $c$ and radius $\rho$ satisfy, for $\eta_0=\min(\eta,\pi/3)$,
\begin{equation}\label{eq:circles-radius}
 h\le R_\eta:=\log\big(\sqrt3\cot(\eta_0/2)\big),\qquad
 \rho\le\chi_0(1-|c|),\quad\chi_0=\tanh R_\eta<1.
\end{equation}
\end{lemma}
\begin{proof}
At exterior angle $\pi-\Delta$, Bobenko--Springborn's formulas \cite[Eqs.~(7)--(8)]{BS2004} give $A_\Delta$ and $\Phi_\Delta$, the latter extending to $v=0$ by continuity.
Since $a_\Delta(x)$ decreases with $|x|$, differentiation gives \eqref{eq:circles-cap-derivatives}, with $\partial_2\Phi_\Delta>0$ for $v<0$.
For a longest covered arc, $A_\Delta(-u)=\Delta-A_\Delta(u)$ and $(1-e^u)/(1+e^u)=e^{-h}$ give
\begin{equation*}
 \pi/3\le\Phi_\Delta(u,v)\le\Phi_\Delta(u,0)=2\arctan(e^{-h}\tan(\Delta/2)).
\end{equation*}
This gives $h\le R_\eta$.
The points with signed coordinates $|c|\pm\rho$ on the diameter through $c$ are hyperbolic distance $2h$ apart.
Thus $\tanh h=2\rho/(1-|c|^2+\rho^2)\ge\rho/(1-|c|)$ since $\rho<1-|c|$.
\end{proof}

\phantomsection\label{par:finite-comparison}\emph{Finite comparison.}
Let $I$ be a finite vertex set in a trivalent graph with $0<\Delta_e<\pi$ on edges incident to $I$.
Suppose $u,v<0$ on $I$ and $u\le v\le0$ on neighbors outside $I$.
If the half-angle sums on $I$ are at least $\pi$ for $u$ and at most $\pi$ for $v$, then $u\le v$ on $I$.
Suppose $m=u_F-v_F>0$ is the maximum of $u-v$ on $I$.
Then $u_G-m\le v_G\le0$ for each neighbor $G$.
For $e=FG$ the derivative signs in \eqref{eq:circles-cap-derivatives} give
$\Phi_{\Delta_e}(u_F,u_G)<\Phi_{\Delta_e}(v_F,u_G-m)\le\Phi_{\Delta_e}(v_F,v_G)$, contradicting the assumed sums.

\begin{lemma}\label{lem:marked-comparison}
Let $(C_F^S)$ and $(C_F^C)$ be locally compatible families on the same trivalent graph with the same labels $0<\Delta_e<\pi$.
Suppose $C_F^S\Subset B(q,R)$ for every $F$ and the set $I=\{F:C_F^C\Subset B(p,r)\}$ is finite.
Then the hyperbolic radii in the respective ambient disks satisfy $h_F^S\le h_F^C$ on $I$.
For any $F$ with $q\in\partial C_F^S$ and $p\in\partial C_F^C$,
\begin{equation}\label{eq:comp-marked}\rho_F^S/R\le\rho_F^C/r.\end{equation}
\end{lemma}
\begin{proof}
For each edge from $F\in I$ to $G\notin I$, contract $C_G^C$ about a common boundary point with $C_F^C$ until internally tangent to $\partial B(p,r)$, if necessary.
The resulting horodisk lies in the original disk and has the same normal at the fixed point. It therefore preserves the label and covers no larger arc on $\partial C_F^C$.
With zero outer coordinates the comparison family has half-angle sums at most $\pi$ on $I$.
The source has negative outer coordinates and sums $\pi$, so \hyperref[par:finite-comparison]{finite comparison} gives $h_F^S\le h_F^C$ on $I$.

Map both ambient disks onto $\U$ by similarities.
By Lemma~\ref{lem:circle-cap}, $m(C):=\tfrac12\tanh h=\rho/(1-|c|^2+\rho^2)$ is invariant under disk automorphisms and equals $\rho$ when $0\in\partial C$.
This proves \eqref{eq:comp-marked} on $I$. Off $I$ we have $2\rho_F^C\ge r$ and $2\rho_F^S<R$.
\end{proof}

\begin{proposition}\label{prop:disk-rigidity}
Two full realizations on $\U$ with the same labels $0<\Delta_e<\pi$ differ on vertices by a holomorphic disk automorphism.
They agree if both send two given distinct vertices to zero and the positive real ray, respectively.
\end{proposition}
\begin{proof}
Each family is locally compatible, with every disk compactly contained in $\U$ by Lemma~\ref{lem:convex-boundary}.
Compare the first in $\U$ with the second in $r\U$, $0<r<1$.
Only finitely many disks of the second family lie in $r\U$, since their faces meet $\overline{r\U}$.
For each face let $r\uparrow1$ in Lemma~\ref{lem:marked-comparison}. Reversing the comparison gives equality of hyperbolic radii.

Move corresponding hyperbolic centers to zero.
By \eqref{eq:circles-cap} the covered arcs have equal angular lengths, so a rotation matches the ordered sites.
The resulting automorphisms agree on the two shared sites of adjacent faces, hence coincide.
Fixing zero and the positive real ray forces the identity.
\end{proof}
Under \eqref{eq:intro:gaps}, Lemmas~\ref{lem:source-circumdisks} and~\ref{lem:mobius-chord} transport rigidity to half-planes.
In either round domain the anchor stabilizer moves the second site along a hyperbolic circle meeting each ray from the anchor once.
Thus the frame determines the automorphism.

\subsection{Finite patterns and ring bounds}

Assume \eqref{eq:intro:flat-excess}--\eqref{eq:intro:gaps} for the rest of this section unless weaker hypotheses are stated.
In particular $\deg_T(v)\le 2\pi/\eta$.

\begin{lemma}\label{lem:dual-disks}
The dual cellulation admits an exhaustion by finite regular disks of whole faces, each interior to the next and chordless (no interior edge joins rim vertices).
Interior stars are complete. Trivalence allows at most one interior spoke at each rim vertex.
\end{lemma}
\begin{proof}
Fix a finite connected dual subcomplex $K$. The union $P$ of all closed dual faces meeting $K$ contains $K$ in its interior. At each boundary vertex the faces of $P$ form a single sector by trivalence, so $\partial P$ consists of disjoint cycles.
Adjoining the relatively compact components of $|T|\setminus P$ leaves only the outer cycle as boundary. The resulting disk has finitely many faces by local finiteness.
Any chord misses $K$, so we can cut along it and keep the side containing $K$. Since each cut removes at least one face, we obtain a chordless disk with $K$ still in its interior.
To exhaust the dual, enumerate its faces and at each stage choose $K$ to contain the preceding disk and the next face.
\end{proof}

\begin{figure}[!htbp]
	\centering
	\includegraphics[clip]{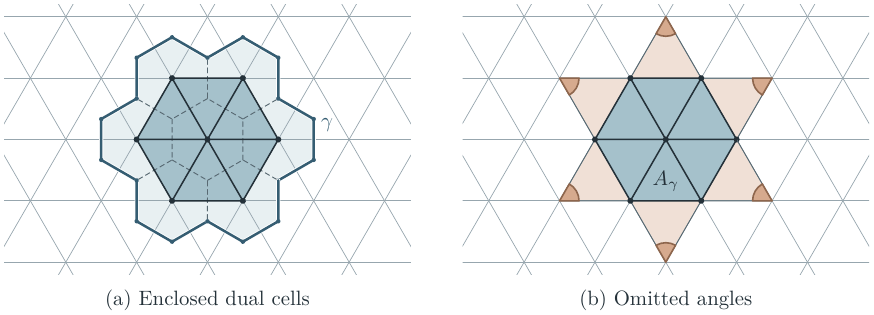}
	\caption{Dual cycles and finite excess.}
	\label{fig:dual-cycle}
\end{figure}

\begin{lemma}\label{lem:dual-cycles}
Assume vertex flatness and $0<\Delta_e<\pi$.
The \emph{surplus} $s_\gamma=\sum_{e^*\in\gamma}(\pi-\Delta_e)-2\pi$ of a simple dual cycle vanishes on facial cycles.
Finite strict excess is equivalent to $s_\gamma>0$ for every nonfacial simple dual cycle $\gamma$.
The finite disks of Lemma~\ref{lem:dual-disks} inherit these cycle conditions.
\end{lemma}
\begin{proof}
For a finite subcomplex $A$ put $S=V(A)$. Write $T[S]$ for the induced subcomplex and $\partial_E S$ for the edges with just one endpoint in $S$.
Summing flatness over $S$ as in Rivin \cite[\S4]{Rivin2003} gives
\begin{equation}\label{eq:ref:cycle-excess}
 2\left(\sum_{e\in E(A)}\Delta_e-\pi|A_2|\right)
 =\sum_{e\in\partial_E S}(\pi-\Delta_e)
 +2\sum_{e\in E(T[S])\setminus E(A)}(\pi-\Delta_e)-2\pi\chi(A).
\end{equation}
Let $S$ index the dual faces enclosed by $\gamma$ and put $A_\gamma=T[S]$ (Figure~\ref{fig:dual-cycle}(a)).
In the Euler count for the enclosed disk, rim edges cancel rim vertices. The interior cells correspond to simplices of $A_\gamma$ in reverse dimension, so $\chi(A_\gamma)=1$.
Since the cut is dual to $\gamma$, \eqref{eq:ref:cycle-excess} gives excess $s_\gamma/2$.
A nonfacial $\gamma$ encloses adjacent faces, so $A_\gamma$ has an edge and strict excess gives $s_\gamma>0$.
In a full realization this excess is the sum of omitted angles by \eqref{eq:obstruction:excess} (Figure~\ref{fig:dual-cycle}(b)).
The cycle enclosing just two dual faces sharing $e^*$ has surplus $2\Delta_e$.

Conversely, additivity of excess reduces us to connected $A$ with an edge.
The dual faces indexed by $S$ form a connected union with disjoint boundary cycles by trivalence.
The outer cycle encloses at least two faces, so the cut contributes more than $2\pi$.
Since $\chi(A)\le1$, \eqref{eq:ref:cycle-excess} gives strict excess.
Each disk inherits the conditions since it contains the regions enclosed by its cycles.
\end{proof}

Ge--Yu--Zhou \cite[Theorem~1.1]{GYZ2026v5} give embedded patterns on $\mathcal D$ with $\Theta(e^*)=\Delta_e$.
Their type theorem \cite[Theorem~1.4]{GYZ2026v5} requires bounded degree and uniformly positive nonfacial surplus.
To allow surpluses tending to zero (Example~\ref{par:split-disk}), we use finite patterns.

By Lemma~\ref{lem:dual-cycles} and \cite[Definitions~2.7, 2.9 and Theorem~2.11]{GYZ2026v5}, each chordless disk admits an embedded hyperbolic pattern with rim horocycles.
At rim edges retain only the inner kite triangle.
Each kite triangle has angle $\pi-\Delta_e$ at its face point.
Interior fans and rim half-fans bound the union by disjoint complete geodesics, consecutive sides sharing ideal endpoints.
The connected interior lies on one side of each geodesic, so the union is convex and the exterior ideal intervals have disjoint interiors.

We adapt Ge--Yu--Zhou's proof \cite[Lemmas~3.4, 3.6--3.7]{GYZ2026v5} by comparing areas of sectors as in Figure~\ref{fig:crossed-sectors}(c).

\begin{lemma}[Local ring lemma]\label{lem:fixed-ring}
On a finite regular dual disk $P$ with trivalent interior vertices, assign edge lengths $\pi-\Delta_e\in(0,\pi)$.
Suppose every nonfacial simple cycle has length $>2\pi$ and adjacent vertices $F,G$ are both at distance $>\pi$ from the rim.
Then $C^{-1}\le r_G/r_F\le C$ for Euclidean or hyperbolic ideal patterns on $P$ with complete interior fans, disjoint kite interiors and labels near $\Delta|_P$.
The constant and neighborhood depend only on $P,F,G,\Delta|_P$.
\end{lemma}
\begin{proof}
Since $P$ is finite, choose $0<\delta<\pi/3$ so that for all nearby labels, edge lengths exceed $\delta$, nonfacial simple cycles have length $>2\pi+\delta$ and $F,G$ are at distance $>\pi+\delta$ from the rim.
Choose $0<\mu<\sin\delta$ so that in either geometry $X$, increasing a disk radius $0<a\le r_F$ to $(1+\mu)a$ multiplies its area by less than $1+\delta/(2\pi)$.
In $\mathbb H^2$ use the area formula $4\pi\sinh^2(a/2)$ and $r_F\le R_\delta$ by Lemma~\ref{lem:circle-cap}.

The triangles of each interior kite make equal angles at each center.
The half-angles at an interior center, one per kite, sum to $\pi$. Across an interior edge the two half-angles sum to less than $\pi-\delta$.
At radius $r$ such a half-angle $\alpha$ satisfies $\alpha<\delta$ if its chord has length $\ell<2\mu r$.
Indeed, $\alpha<\pi-\delta$ and $\sin\alpha\le\ell/(2r)$, with $\sin\alpha=\sinh(\ell/2)/\sinh r$ in $\mathbb H^2$.

Let $m$ be the number of face points.
By symmetry it suffices to exclude $2r_G<\mu(\mu/3)^m r_F$.
Suppose this holds and fix a shared face point $x$.
One of the $m+1$ disjoint intervals $[\mu a,3a)$, $a=r_F(\mu/3)^j$, $0\le j\le m$, contains no distance from $x$ to a face point.
For this $a$ let $S$ be the face points in $B_X(x,\mu a)$.
Both shared points lie in $S$ since they are at most $2r_G<\mu a$ apart.
The third point on $F$ lies outside $S$, or all three half-angles would be $<\delta$.

Among edges incident to an interior vertex, mark those with just one chord endpoint in $S$.
By trivalence $F$ has two marks and other interior vertices two or none.
Each marked chord crosses the empty annulus and has length $>(3-\mu)a>2a$.
Its perpendicular bisector joins the centers even for an ideal center. Thus the kite triangle at the endpoint in $S$ contains a sector of radius $a$ with angle equal to the marked edge length.
The sectors have disjoint interiors in $B_X(x,(1+\mu)a)$, so area comparison bounds the total marked length strictly below $2\pi+\delta$.

The marked branches from $F$ form a facial cycle, since two edge-disjoint paths to the rim or a nonfacial cycle would be too long.
Its face point is the third point on $F$, outside $S$.
At each cycle center the radius is at least $a$ and the other two points lie in $S$, so the unmarked half-angle is $<\delta$.
The marked half-angles sum to more than $\pi-\delta$ per center but less than $\pi-\delta$ per edge, impossible on a cycle.
\end{proof}
By Lemmas~\ref{lem:dual-disks} and~\ref{lem:dual-cycles}, any fixed finite dual path lies in such a disk at graph distance $>\pi/\eta$ from the rim.
Restriction preserves complete interior fans and disjoint kite interiors. Under edgewise label convergence the bounds thus hold eventually along the path, with constants depending on the disk and its limiting labels.

\subsection{Extremal length and straightening}

\begin{lemma}\label{lem:dual-escape}
Assume $d=\sup_v\deg_T(v)<\infty$.
Then the primal graph and $\mathcal D$ have the same VEL type.
If $\mathcal D$ is VEL-hyperbolic, $\VEL(W_j,\infty)\to0$ whenever finite connected sets $W_j\subset V(\mathcal D)$ increase to an infinite set.
Equivalently, for every finite $A\subset V(\mathcal D)$ and $c>0$, one finite set contains every finite connected $W$ meeting $A$ with $\VEL(W,\infty)\ge c$.
\end{lemma}

\begin{proof}
For finite nonempty $W\subset V(\mathcal D)$ let $U$ consist of the vertices of faces in $W$.
Transfer weights in either direction by summing over incident faces or vertices.
By Cauchy--Schwarz the squared mass increases by at most a factor $3d$.
For a primal escape $(v_i)$ from $U$, take $F_{-1}\in W$ containing $v_0$ and $F_i\supset v_iv_{i+1}$.
Join $F_{i-1}$ to $F_i$ by a simple path in the fan at $v_i$.
Its length is at most the weight assigned to $v_i$, counting junctions once.
Conversely, along a dual escape $(F_i)$ take $v_i\in F_i\cap F_{i+1}$ and delete consecutive repetitions.
The weight of $v_i$ is at most that assigned to $F_i$.
Local finiteness preserves escape, so the VELs from $U$ and $W$ to infinity differ by at most a factor $3d$.

For VEL-hyperbolic $\mathcal D$, apply \cite[Lemma~7.3]{He1999} to the increasing connected primal vertex sets of $W_j$, taking zero auxiliary angles to satisfy both cycle conditions.
Comparison gives $\VEL(W_j,\infty)\to0$.
If the last assertion failed, arbitrarily long simple paths from some $a\in A$ would lie in such sets $W$. By local finiteness a subsequence converges to a ray.
Each prefix has VEL to infinity at least $c$ by monotonicity, a contradiction.
Conversely, taking $A=W_1$ rules out a positive lower bound for $\VEL(W_j,\infty)$.
\end{proof}

To pass coverage to the limit we need finitely many fixed faces for each ball.
Consider embedded patterns satisfying \eqref{eq:intro:gaps}, either Euclidean with locally finite closed kites filling $H$ or finite hyperbolic with rim horocycles.
Write $W(B)=\{F:S_F\cap B\ne\varnothing\}$ for the finite centers whose clipped stars meet $B$, and $W_n(B)$ at stage $n$.
In the plane $o_F=c_F$ and $r_F=\rho_F$.

\begin{lemma}\label{lem:finite-crossing}
For $0<A<R$ put $W=W(B_X(q,A))$, assuming $\overline B_X(q,R)\Subset H$ if $X=\mathbb E^2$.
There is a vertex metric on $\mathcal D$ giving every escape from $W$ length at least one, with squared mass at most
\begin{equation}\label{eq:ref:crossing-mass}
 C_\eta\frac{\area_X B_X(q,R)}{(R-A)^2}+\mathbf1_{\{X=\mathbb H^2\}}\frac{2\pi e^R}{\eta}.
\end{equation}
Here $C_\eta$ depends only on $\eta$.
In $\mathbb H^2$ the metric is supported on the finite disk and every path from $W$ to the rim has length at least one.
\end{lemma}

\begin{figure}[!htbp]
\centering
\includegraphics[clip]{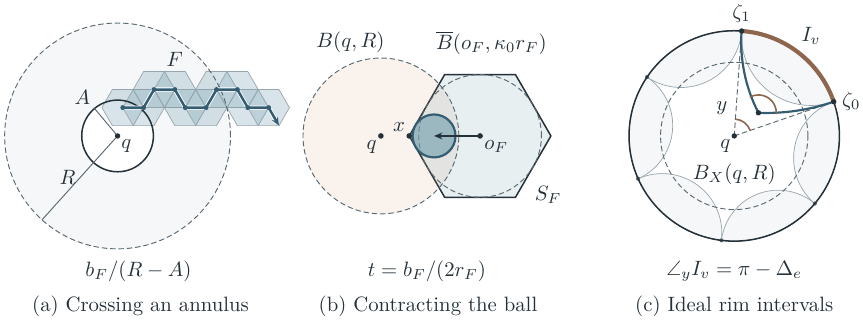}
\caption{Clipped-star geometry for the annular crossing estimate.}
\label{fig:clipped-star-rim}
\end{figure}

\begin{proof}
Put $B=\overline B_X(q,R)$ and $\psi=\min(R,d_X(q,\cdot))$.
Give each finite center weight $b_F/(R-A)$, where $b_F=\operatorname{osc}_{S_F}\psi$.
Along a chain of finite centers from $W$, successive clipped stars share a face point (Figure~\ref{fig:clipped-star-rim}(a)).
Hence $\sup\psi\le A+\sum_F b_F$ on their union, counting visits.
Such chains with weight below one stay in $B$, precluding Euclidean escape by local finiteness.

In $\mathbb H^2$ also give weight one to rim vertices $v$ with spoke $vF$ and $S_F\subset B$. All remaining vertices have weight zero.
Every escape reaches the rim. If the preceding chain weighs less than one, the first rim vertex has weight one.

For $b_F>0$ take $x\in S_F$ nearest $q$.
Contract the kernel ball of Lemma~\ref{lem:local-stars} toward $x$ along geodesics by a factor $t=b_F/(2r_F)\le1$.
The image lies in $S_F$ by the kernel property and in $B$ since $d_X(q,x)+2tr_F=d_X(q,x)+b_F\le R$ (Figure~\ref{fig:clipped-star-rim}(b)).
At distance $s$ from $x$ the Jacobian is $t^2$ in the plane and $t\sinh(ts)/\sinh s\gtrsim_\eta t^2$ in $\mathbb H^2$, where $s\le2r_F\le2R_\eta$ by Lemma~\ref{lem:circle-cap}.
Thus $b_F^2\lesssim_\eta\area_X(S_F\cap B)$ by the kernel radius in Lemma~\ref{lem:local-stars}, and the areas sum to at most $2\area_X B$.

To count rim vertices of weight one, orient the rim positively.
At each such vertex $v$ with spoke $vF$, the outgoing side $e^*$ bounds an exterior ideal interval.
By trivalence its rim triangle has face point $y\in S_F\subset B$ (Figure~\ref{fig:clipped-star-rim}(c)).
The interval subtends $\pi-\Delta_e\ge\eta$ at $y$, hence at least $e^{-R}\eta$ at $q$ by the Poisson kernel ratio bound $e^{d_{\mathbb H}(q,y)}$.
Disjoint interval interiors give the rim term in \eqref{eq:ref:crossing-mass}.
\end{proof}

\begin{lemma}\label{lem:finite-cell-capture}
Let $\mathcal D$ be VEL-hyperbolic with bounded dual face degree.
Suppose each fixed finite incidence neighborhood is eventually interior.
Fix $0<A<R$, with $\overline B_X(q,R)\Subset H_n$ eventually in the Euclidean case.
If $W_n(B_X(q,A))$ meets a fixed finite set $I$ of faces for all large $n$, then some finite set $J$ of faces satisfies $B_X(q,A)\subset\bigcup_{F\in J}S_F^{(n)}$ for all large $n$.
\end{lemma}

\begin{proof}
Choose a component $C_n$ of $W_n(B_X(q,A))$ meeting $I$. It is finite by local finiteness on the closed ball.
Lemma~\ref{lem:finite-crossing} gives $\VEL(C_n,\infty)\ge c>0$, so Lemma~\ref{lem:dual-escape} puts all $C_n$ in one finite set $J$.

Eventually all cells incident to $J$ are interior.
The clipped stars indexed by $C_n$ meet the ball in a nonempty relatively closed set.
At each point of this set the indices of all containing stars are connected in $\mathcal D$.
In a kite interior there are at most two adjacent indices. On a radial edge or at a center the star of that center connects them. At a face point they form a cycle.
Thus every star containing the point has index in $C_n$.
The incident kites cover a neighborhood, each kite covered by its two clipped stars.
A smaller neighborhood avoids the finitely many such closed stars missing the point. This proves relative openness, hence coverage.
\end{proof}

\phantomsection\label{par:segment-lifting}\emph{Segment lifting.}
A local homeomorphism from a connected surface to a simply connected domain $H$ is a homeomorphism if each compact segment lifts from every initial preimage.
Lifting polygonal paths gives surjectivity.
On balls, radial lifts from each preimage of the center give continuous inverse branches by finitely many charts along each lift.
Reversing the lifts shows that the branches are disjoint and exhaustive. Simple connectivity makes the covering one-sheeted.

\begin{proposition}\label{prop:plane-incidence-straightening}
Let $g:|T|\to H$ be an orientation-preserving local PL homeomorphism into a simply connected planar domain, with $0<\Delta_e<\pi$.
Suppose only finitely many vertices map into each compact subset of $H$.
If every escaping dual path has infinite exterior angle sum, then $g$ is full.
\end{proposition}
\begin{proof}
Suppose a segment has an incomplete lift with limiting image $p\in H$. The lift leaves every finite subcomplex, since a cluster point would extend it.
Choose $\overline B(p,2a)\subset H$.
A tail of length $L$ over $B(p,a)$ misses the closed stars of the finitely many vertices mapping into $\overline B(p,2a)$.
In particular it misses vertices. If it followed an edge, uniqueness of lifts would keep it there, contrary to escape.
Its transverse crossings thus give an escaping dual path with $I_a=\varnothing$.
By \eqref{eq:finite-segment-crossing} every prefix has exterior angle sum at most $\pi+L/a$, a contradiction.
The \hyperref[par:segment-lifting]{segment-lifting criterion} gives fullness.
\end{proof}

\subsection{The intrinsic disk--plane criterion}\label{sec:intrinsic-criterion}

For radii $0<s_F<\infty$ put
\begin{equation*}
	u_F=\log\tanh(s_F/2),\qquad
	K_F^{\mathbb H}(s)=2\pi-2\sum_{G\sim F}\Phi_{\Delta_e}(u_F,u_G).
\end{equation*}
Such radii form a \emph{positive hyperbolic barrier} if $K_F^{\mathbb H}(s)\le0$ everywhere.
We allow $\inf_F s_F=0$.

For the $N$th disk of an exhaustion as in Lemma~\ref{lem:dual-disks}, let $o_N(F)$ and $r_N(F)$ be the hyperbolic center and radius of the circle at an interior vertex $F$.
Fix a root face $F_0$.
For a \emph{normalized blow-up}, move $o_N(F_0)$ to zero by a disk automorphism and scale the Euclidean root radius to one.

\begin{theorem}\label{thm:intrinsic-disk-criterion}
Under \eqref{eq:intro:flat-excess}--\eqref{eq:intro:gaps}, $r_N(F)$ decreases to a limit $r_\infty(F)$ independent of the exhaustion.
The following are equivalent.
\begin{enumerate}
\item $r_\infty(F_0)>0$.
\item A positive hyperbolic barrier exists.
\item $\mathcal D$ is VEL-hyperbolic.
\item The data have a full straight realization on $\U$.
\end{enumerate}
In this case $K^{\mathbb H}(r_\infty)=0$ and $r_\infty$ is the pointwise greatest positive hyperbolic barrier.
If $r_\infty(F_0)=0$, then $\mathcal D$ is VEL-parabolic and every sequence of normalized blow-ups has a subsequence converging on each finite incidence subcomplex.
Every such limit is nondegenerate, has locally finite closed kites filling $\C$, and straightens to a full plane realization using all faces of $T$.
\end{theorem}

\begin{proof}
\emph{Radius limits.}
With zero rim coordinates, \hyperref[par:finite-comparison]{finite comparison} gives unique radii $r_P$ on each finite disk $P$.
On its interior $r_Q\le r_P$ for $P\subset Q$ and $s\le r_P$ for any barrier $s$.
The limits agree for any two exhaustions since each eventually contains every fixed disk of the other.
Center the root at zero.
Since adjacent disks intersect, Lemma~\ref{lem:fixed-ring} along fixed paths gives for each $F$ and all large $N$
\begin{equation*}
 r_N(F)\asymp_F r_N(F_0),\qquad d_{\mathbb H}(o_N(F),0)=O_F(r_N(F_0)).
\end{equation*}
A positive root limit therefore gives positive radii solving the fan equations by continuity, hence the greatest barrier.
Conversely each barrier bounds the limit below, proving (i)$\Leftrightarrow$(ii).

\emph{Local limits.}
The path bounds keep each fixed circle compactly in $\U$ if $r_\infty(F_0)>0$.
Otherwise put $z=t_Nw$, $t_N=\tanh(r_N(F_0)/2)$.
Dividing the Poincar\'e metric by $2t_N$ gives $|dw|/(1-t_N^2|w|^2)$, tending smoothly to $|dw|$ on compact sets.
In either metric the path bounds keep the radii bounded above and away from zero on each finite incidence subcomplex.
Passing to a diagonal subsequence, we obtain convergence of centers and face points on all such subcomplexes. The fixed angles $\pi-\Delta_e$ prevent degeneration of the kite triangles.
The fans remain complete, so the \hyperref[par:cell-embedding]{embedding observation} gives an embedded pattern locally finite in its carrier.

\emph{Coverage.}
Suppose $\mathcal D$ is VEL-hyperbolic.
Since the clipped root star contains zero, Lemma~\ref{lem:finite-cell-capture} covers each $B_{\mathbb H}(0,A)$ by the clipped stars of finitely many fixed faces for all large $N$.
The path bounds put these stars in $\overline B_{\mathbb H}(0,C_A r_N(F_0))$, forcing $r_\infty(F_0)\ge A/C_A>0$.
The corresponding closed kites cover the ball in every limit. Thus the kites fill $\U$.

Conversely, suppose the root limit is positive. Moving each limiting hyperbolic center in turn to zero shows that its complete fan partitions the circle into covered arcs.
By \eqref{eq:en:center-harmonic} the Euclidean centers have bounded $a$-harmonic coordinates, at least one nonconstant by transverse intersection.
Since the dual is trivalent and $0<a_e\le\tfrac12\cot(\eta/2)$, VEL-parabolicity would force recurrence and constancy \cite[Lemmas~5.4--5.5]{He1999}.
This proves (i)$\Leftrightarrow$(iii).
If the root limit is zero, $\mathcal D$ is therefore VEL-parabolic. Every limit of normalized blow-ups then fills $\C$ by Theorem~\ref{thm:source-type}.

\emph{Straightening.}
In both geometries the locally finite kites give locally finite face points, consistently ordered by the positive fans.
By the \hyperref[par:covered-chords]{covered arc argument} and vertex flatness, the chords give a local PL homeomorphism into the convex target.
Every escaping dual path has infinite exterior angle sum by \eqref{eq:intro:gaps}, so Proposition~\ref{prop:plane-incidence-straightening} gives fullness.
Finally (iv) implies (iii) by Theorem~\ref{thm:source-type}.
\end{proof}

A \emph{flat realization} is the intrinsic metric obtained by gluing nondegenerate Euclidean faces of $T$ isometrically with opposite-angle sums $\Delta_e$ and total vertex angles $2\pi$.
Rivin related completeness to recurrence for labels that are rational multiples of $\pi$ bounded away from $0$ and $\pi$ \cite[\S6.1, p.~263]{Rivin2003}.

\begin{corollary}\label{cor:complete-flat-realizations}
Assume \eqref{eq:intro:flat-excess} and \eqref{eq:intro:gaps}. A geodesically complete flat realization exists exactly when simple random walk on the primal graph is recurrent.
Such marked metrics are proportional, and their orientation-preserving developments onto $\C$ differ by similarities.
\end{corollary}

\begin{proof}
By bounded degree, Lemma~\ref{lem:dual-escape} and \cite[Theorems~2.6 and~8.1]{HS1995}, primal recurrence is equivalent to dual VEL-parabolicity.
By Theorems~\ref{thm:source-type} and~\ref{thm:intrinsic-disk-criterion} this is equivalent to a full plane realization, necessarily complete.
Conversely the $2\pi$ fans give vertex charts, so a complete realization admits an orientation-preserving isometric development onto $\C$ by simple connectivity \cite[\S6.1, after Corollary~6.6]{Rivin2003}.

\phantomsection\label{par:plane-rigidity}Lemmas~\ref{lem:source-circumdisks} and~\ref{lem:actual-incidence} give locally finite kites filling $\C$.
Since $\pi-\Delta_e\ge\eta$, B\"ucking's rigidity theorem \cite[Theorem~1.2]{Bucking2019} applies with $\alpha_0=\frac12\min\{\eta,\pi/2\}$ and identifies the circles by similarity.
Their indexed intersections recover the sites and force the similarity to preserve orientation.
\end{proof}

For $r_\infty(F_0)=0$, rotating a fixed neighboring center onto the positive real ray completes the normalization. By subsequential compactness in Theorem~\ref{thm:intrinsic-disk-criterion} and \hyperref[par:plane-rigidity]{plane rigidity}, the normalized blow-ups then converge on finite incidence subcomplexes independently of the exhaustion.

\subsection{Lower bounds for the limiting radii}

In the disk case Theorem~\ref{thm:intrinsic-disk-criterion} gives a full realization on $\U$ with hyperbolic radii $r_\infty(F)$.
By Proposition~\ref{prop:disk-rigidity} these radii are unique.
A constant barrier gives a uniform lower bound.
On the trivalent dual, Ge--Hua--Yu--Zhou \cite[Theorems~1.7 and~1.10]{GHYZ2025} construct such a barrier when $\inf_F\sigma_F>0$,
where $\sigma_F=\sum_{e\subset F}\Delta_e-2\pi$ is the face surplus.

\begin{corollary}\label{cor:barrier-certificates}
Assume vertex flatness and \eqref{eq:intro:gaps}.
A positive hyperbolic barrier exists exactly when the data admit a full realization on $\U$.
A constant barrier exists exactly when $\inf_F\sigma_F>0$.
\end{corollary}
\begin{proof}
To apply Theorem~\ref{thm:intrinsic-disk-criterion} we need finite strict excess. Lemma~\ref{lem:realization-consequences} gives it for full realizations.
For a barrier, sum $\Phi_\Delta(u,v)+\Phi_\Delta(v,u)=\Delta-2A_\Delta(u+v)<\Delta$ from \eqref{eq:circles-cap} over the edges of a finite closed subcomplex $A$ with an edge.
Each face of $A$ contributes at least $\pi$ on the left, giving strict excess.

For $r>0$ put $u=\log\tanh(r/2)$.
By \eqref{eq:circles-cap} the constant radius $r$ is a barrier exactly when
$\sigma_F\ge2\sum_{e\subset F}A_{\Delta_e}(2u)$ on every face.
As $r\downarrow0$, $A_\Delta(2u)=\operatorname{Arg}(1+e^{2u+i\Delta})\to0$ uniformly in $\Delta$, proving sufficiency.
Conversely, a constant barrier implies $\sigma_F>0$ on every face, hence $\Delta_e>2\eta$ by \eqref{eq:intro:gaps}.
For fixed $u$, $A_\Delta(2u)$ has a positive minimum on $[2\eta,\pi-\eta]$, so $\inf_F\sigma_F>0$.
\end{proof}

On the regular $\{3,8\}$ triangulation \cite[Theorem~6.4.3, Remarks~6.4.5 and Example~6.5.3]{Davis2008}, the constant label $\Delta=3\pi/4$ gives flatness and $\sigma_F=\pi/4$. Thus Corollary~\ref{cor:barrier-certificates} gives a constant barrier and a disk realization.

\begin{example}\label{par:split-disk}
Even with $\pi/4\le\Delta_e\le15\pi/16$, splitting one vertex can rule out constant barriers while keeping $\inf_F r_\infty(F)>0$.
Splitting infinitely many vertices can give $\inf_F r_\infty(F)=0$.

Move a site of the regular realization to $0$ by Lemmas~\ref{lem:source-circumdisks} and~\ref{lem:mobius-chord}.
By Proposition~\ref{prop:disk-rigidity} the eightfold symmetry acts by rotation. Vertex transitivity gives the same radius $R<1$ for every such normalized octagon.
In units of $R$ take the neighbors to be the eighth roots of unity.

Replace $0$ by the triangle $[-t,t,it]$ for small $t>0$.
Build outward isosceles triangles on its successive sides with apices $-i,(1+i)/\sqrt2,(-1+i)/\sqrt2$.
Join each inner vertex to the intervening vertices on the shorter octagon arc between its two apices.
Since each apex lies beyond its base and the inner vertices lie inside the octagon, all triangles are positively oriented.
The boundary winds once, so the triangles tile the octagon.

The inner edge labels exceed $\pi/2,\pi/4,\pi/4$ by the respective apex angles, which tend to zero.
Hence $\sigma_F\to-\pi$ on the inner face, ruling out constant barriers.
The inner vertices have $4,4,3$ neighbors on the octagon.
Their dual faces bound a simple cycle of eleven edges with surplus twice the sum of the apex angles by \eqref{eq:ref:cycle-excess}.
Across each leg the opposite angles tend to $\pi/2$ and $3\pi/8$.
All remaining labels tend to $3\pi/4$ as the fans approach the original triangles.

For small $t$ this full disk realization satisfies the stated bounds.
Undoing the normalization by Lemmas~\ref{lem:source-circumdisks} and~\ref{lem:mobius-chord} restores every exterior triangle, so the patch fills the original star.
The unchanged faces retain the lower bound given by the original constant barrier.
The finitely many new faces have positive hyperbolic circumradii, so $\inf_F r_\infty(F)>0$ after a single split.

Now split vertices with disjoint closed stars using $t_k\downarrow0$.
The patches give a locally finite full disk realization in which the eleven-edge cycles have surpluses tending to zero.
The inner faces have hyperbolic circumradii $2\operatorname{arctanh}(t_kR)\to0$, unchanged by transport.
Hence every positive barrier has infimum zero by Theorem~\ref{thm:intrinsic-disk-criterion}.

The Euclidean circumradius of the inner face also tends to zero relative to that of its neighbor across the base.
Before transport the inner face and its neighbor across $[-t,t]$ have respective radii $tR$ and $(1+t^2)R/2$.
Both disks lie in $|z|\le R$, where any disk automorphism $M$ satisfies $|M'|\asymp_R|M'(0)|$.
Comparing circumferences gives the same limit after transport.

To obtain $\inf_e\Delta_e=0$, split each chosen site instead into $\pm t$ in the same coordinates. Join each new site to the five neighbors on its side, including $\pm i$.
The label on $[-t,t]$ is $4\arctan t$, with limiting labels $7\pi/8$ on the four legs and $3\pi/4$ elsewhere.
The two new dual faces bound a cycle of surplus $8\arctan t\to0$.
\end{example}

\section{Dirichlet data and local development}\label{sec:energy}

He--Schramm \cite[Theorem~1.2]{HSInverse1995} transfer circle packings with carrier $\U$ to any proper simply connected planar domain while preserving tangencies. One may prescribe a center and the direction to a neighboring center.

Fix a full straight realization $f_*:|T|\to\U$ of $(T,\Delta)$ under \eqref{eq:intro:gaps} and an oriented edge $v_0v_1$.
By Lemmas~\ref{lem:source-circumdisks} and~\ref{lem:mobius-chord} we may take $f_*(v_0)=0$ and $f_*(v_1)=L\in(0,1)$. Identify $|T|$ with $\U$ via $f_*$.

\begin{figure}[!htbp]
\centering
\includegraphics[clip]{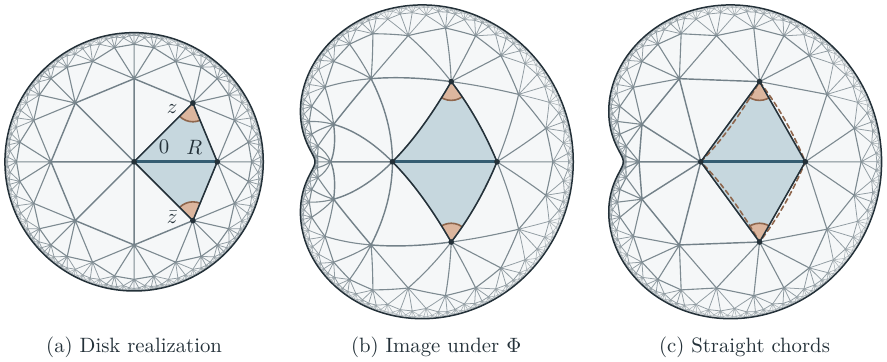}
\caption{The angles opposite $[0,R]$. Dashes in (c) trace the arcs in (b).}
\label{fig:conformal-chords}
\end{figure}

Conformal maps preserve angles between curves.
Joining the images of sites by chords can change $\Delta$ (Figure~\ref{fig:conformal-chords}).
Rotate the regular star in Example~\ref{par:split-disk} so that $z=Re^{i\pi/4}$ and $\bar z$ lie opposite $[0,R]$.
For $\Phi(w)=w+\tfrac25w^2$, univalent on $|w|<5/4$ since $\operatorname{Re}\Phi'>0$ there, the angle at $\Phi(z)$ is the argument of
\begin{equation*}
 \frac{\Phi(R)-\Phi(z)}{-\Phi(z)}
 =(1-e^{-i\pi/4})\left(1+\frac{2R}{5+2z}\right).
\end{equation*}
The first factor has argument $3\pi/8$, the angle at $z$.
Since $\operatorname{Im}z>0$ and $|2R/(5+2z)|<2/5$, the second has argument in $(-\pi/4,0)$. Both opposite angles therefore decrease by symmetry.

To preserve $\Delta$ we vary the circumradii.
Continuous boundary values $B$ for the logarithmic radius changes determine a local development $F_B$.
For analytic targets we choose $B$ by matching boundary tangents up to rotation and reparametrization (Section~\ref{sec:flux}).

For a fixed uniformized pattern, Lam parametrizes finite-energy logarithmic radius changes by $H^{1/2}$ boundary values, allowing nonembedded developments.
He uses the exterior angle $\Theta_{e^*}=\pi-\Delta_e$ and assumes transience, bounded vertex and face degrees, two-sided angle bounds and uniformly positive nonfacial surplus \cite[Definitions~1.1--1.2 and~1.4, Corollary~1.8, \S2.3]{Lam2026}.

\subsection{Trace energy on the reference disk}
The logarithmic radius changes are defined on faces and the angular potential on vertices. We compare their traces using both graph energies.
Write $z_i=f_*(i)$ for the sites, $c_F,\rho_F^*$ for the circumcenters and radii, and $\ell_e,D_e$ for the edge lengths and center distances.
For $e=i\to j$ with left and right faces $F,G$, put $\nabla_eu=u_j-u_i$ for vertex functions and $\nabla_ev=v(G)-v(F)$ for face functions.
With $x_e^*=\log(\rho_G^*/\rho_F^*)$, the dual weights $a_e^*=a_{\Delta_e}(x_e^*)$ and primal weights $w_e^*=1/(2a_e^*)$ are independent of orientation.

Put $\delta(z)=1-|z|$, $\delta_F=\delta(c_F)$ and $\zeta_F=c_F/|c_F|$ (arbitrary in $S^1$ if $c_F=0$). Lemmas~\ref{lem:source-circumdisks} and~\ref{lem:circle-cap} give
\begin{align}
 C_F^*:=\overline B(c_F,\rho_F^*)&\Subset\U,\qquad \rho_F^*\le\chi_0\delta_F,\label{eq:ref:depth}\\
 (1-\chi_0)\delta_F&\le\delta(z)\le(1+\chi_0)\delta_F\qquad(z\in C_F^*).\label{eq:en:depth}
\end{align}
Faces sharing a vertex thus have comparable depths $\delta_F$. Local finiteness gives $\delta_F,\rho_F^*\to0$ off finite sets.
In the kite $K_e$ the altitudes from the endpoints of $e$ to the line of centers sum to $\ell_e$.
The kites have disjoint interiors by Lemma~\ref{lem:actual-incidence}, so
\begin{equation}\label{eq:en:kites}\area K_e=\ell_eD_e/2=a_e^*D_e^2=w_e^*\ell_e^2/2,\qquad\sum_e\area K_e\le\pi.\end{equation}

\begin{lemma}\label{lem:harmonic-sampling}
	For every real harmonic \(H\) on \(\U\) of finite Dirichlet energy,
	\begin{equation}\label{eq:en:sampling}
		\sum_{e=ij}w_e^*|H(z_j)-H(z_i)|^2
		+\sum_{e^*=FG}a_e^*|H(c_G)-H(c_F)|^2
		\le C_{\chi_0}\int_\U|\nabla H|^2.
	\end{equation}
\end{lemma}

\begin{proof}
For each $e$ choose an incident face $F$.
By \eqref{eq:en:depth}, $K_e$ has diameter $O_{\chi_0}(\delta_F)$ and vertex depths comparable to $\delta_F$.
Concavity of $\delta$ and the diameter bound give $\delta(x)\asymp_{\chi_0}\delta_F$ along both diagonals.
Let $U_e$ be the union of $B(x,\delta(x)/2)$ over these $x$.
The submean inequality gives $|\nabla H(x)|^2\lesssim_{\chi_0}\delta_F^{-2}\int_{U_e}|\nabla H|^2$.
Cauchy--Schwarz along the diagonals and \eqref{eq:en:kites} bound the contribution of $e$ by
$C_{\chi_0}\area(K_e)\delta_F^{-2}\int_{U_e}|\nabla H|^2$.

Fix $y$ and sum over $e$ with $y\in U_e$. Then $\delta(y)\asymp_{\chi_0}\delta_F$ and $K_e\subset B(y,C_{\chi_0}\delta(y))$.
Disjoint kite interiors give $\sum_{e:y\in U_e}\area(K_e)/\delta_F^2\lesssim_{\chi_0}1$.
Interchanging sum and integral proves \eqref{eq:en:sampling}.
\end{proof}

For positive edge weights $w$ set $E_w(u)=\sum_e w_e(\nabla_eu)^2$ on real vertex or face functions, counting each edge once.
Write $E_w(u,v)$ for its polarization on functions of finite energy.
Identify vertex functions with their nodal interpolants $I_Tu$ and give $\mathcal V_*=\{u:E_{w^*}(u)<\infty\}$ the norm $(|u(v_0)|^2+E_{w^*}(u))^{1/2}$.

We use real $H^{1/2}(S^1)$ and its dual $H^{-1/2}$.
On $S^1$ a subscript zero denotes zero mean or annihilation of constants.
For the Poisson extension $P_f$ and Fourier coefficients normalized by $d\theta/(2\pi)$, write $E_\U(f)=\int_\U|\nabla P_f|^2=2\pi\sum_n|n||\widehat f(n)|^2$.
\begin{theorem}[Traces of PL functions]\label{thm:trace-space}
\begin{enumerate}
\item $\mathcal V_*$ is the continuous PL subspace of $H^1(\U)$, with equivalent norms and
\begin{equation}\label{eq:en:pl-energy}E_{w^*}(u)=\int_\U|\nabla u|^2.\end{equation}
\item The trace is a bounded surjection from $\mathcal V_*$ to $H^{1/2}(S^1)$. Its kernel is the $H^1$-closure of finite sums of nodal hats on $T$.
\item For positive $w\asymp w^*$, each $f\in H^{1/2}$ has a unique extension $\mathcal H_w f\in\mathcal V_*$ minimizing $E_w$.
On $L^2(S^1,d\theta)$ the form $E_w^\partial(f)=E_w(\mathcal H_w f)$ is regular, closed, symmetric and Markov, with domain $H^{1/2}$, kernel the constants and
\begin{equation}\label{eq:en:trace-comparison}cE_\U(f)\le E_w^\partial(f)\le CE_\U(f).\end{equation}
\end{enumerate}
\end{theorem}

\begin{proof}
\emph{Energy and norms.} A Cauchy sequence in $\mathcal V_*$ converges vertexwise along finite paths from $v_0$.
The weighted differences $\sqrt{w_e^*}\nabla_eu$ of the limit $u$ agree with the $\ell^2$ limit, proving completeness.
For the two angles opposite $e$ we have
$|\cot\alpha|/w_e^*=2|\cos\alpha|\sin\alpha'/\sin\Delta_e\le C_\eta$
(use $\alpha'<\Delta_e$ for $\Delta_e\le\pi/2$). For $u\in\mathcal V_*$ the face cotangent formulas thus sum absolutely. Grouping terms by edge gives \eqref{eq:en:pl-energy}.
Let $u_F$ be the mean of $u$ on a fixed face $F$ at $v_0$.
By affinity, $|u_F|\le |u(v_0)|+C\|\nabla u\|_2$ and $|u(v_0)|\le C\|u\|_{L^2(F)}$, with $C$ depending on $F$.
Poincar\'e on expanding concentric disks containing $F$, normalized by $u_F$, gives $\|u\|_{L^2(\U)}\lesssim |u(v_0)|+\|\nabla u\|_2$.
Thus the norms are equivalent and $\mathcal V_*$ is closed in $H^1$ by completeness.

\emph{Trace and kernel.}
For PL $u\in H^1_0(\U)$ let $\theta_r$ be zero for $\delta\le r$, one for $\delta\ge2r$ and linear between.
The finite hat sum $u_r=I_T(\theta_ru)$ differs from $u$ only on faces $F$ in $\{\delta<Cr\}$ by \eqref{eq:en:depth}.
A largest angle of $F$ lies in $[\pi/3,\pi-\eta]$, so its unit side vectors form a uniformly invertible basis.
Taking differences of $(1-\theta_r)u$ along these sides gives
$|\nabla(u-u_r)|\lesssim_\eta|\nabla u|+r^{-1}\max_{i\in F}|u(z_i)|$
on $F$.
Using $\area(F)\max_i|u(z_i)|^2\le12\int_F|u|^2$, we get
\begin{equation*}
 \|\nabla(u-u_r)\|_2^2
 \lesssim \int_{\delta<Cr}(|\nabla u|^2+r^{-2}|u|^2)
 \lesssim \int_{\delta<Cr}|\nabla u|^2\longrightarrow0 .
\end{equation*}
The second bound follows by integrating from the zero trace along almost every radius and applying Cauchy--Schwarz.
Poincar\'e gives convergence in $H^1$, and conversely finite hats have zero trace.

For smooth $f$, $I_TP_f$ has trace $f$ since face diameters tend to zero near $S^1$. Its value at $v_0$ is $\widehat f(0)$ and Lemma~\ref{lem:harmonic-sampling} bounds its energy.
Thus $f\mapsto I_TP_f$ extends by density to a bounded right inverse of the trace.
Any PL $H^1$ function differs from this extension of its trace by an $H^1$ limit of finite hat sums. Closedness of $\mathcal V_*$ gives (i).

\emph{The boundary form.} By weight comparison and Poincar\'e, $E_w^{1/2}$ is an equivalent Hilbert norm on the trace kernel. Take any extension of $f$ in $\mathcal V_*$. Subtract its $E_w$-orthogonal projection onto this kernel to obtain the unique minimizer.
The Dirichlet principle gives the lower bound in \eqref{eq:en:trace-comparison} and harmonic sampling of $P_f$ the upper. The constants depend only on $\eta$ and the weight bounds. Thus the form is closed with kernel the constants.

For $u=\mathcal H_w f$ and a real $1$-Lipschitz map $\kappa$ fixing zero, put $v=I_T(\kappa\circ u)$.
Edgewise contraction gives $E_w(v)\le E_w(u)$, so $v\in\mathcal V_*$.
Since $w_e\gtrsim w_e^*\ge\tan(\eta/2)$, finite energy gives $\operatorname{osc}_F u=\max_{e\subset F}|\nabla_eu|\to0$ off finite face sets.
On $F$, barycentric averaging bounds $|v-\kappa(u)|$ by this oscillation.
Taking radial $L^2$ traces gives $\operatorname{Tr}v=\kappa(f)$, hence $E_w^\partial(\kappa(f))\le E_w^\partial(f)$.
Smooth functions are dense in the form norm and uniformly dense in $C(S^1)$, giving regularity.
\end{proof}
Polarizing $E_w^\partial$ defines the Dirichlet-to-Neumann operator $\Lambda_w:H^{1/2}/\R\to H^{-1/2}_0$ by $\langle\Lambda_w f,g\rangle=E_w^\partial(f,g)$.
For $w,\widetilde w\asymp w^*$ with common bounds put $m=\|\log(w/\widetilde w)\|_\infty$.
Minimization gives $e^{-m}E_{\widetilde w}^\partial\le E_w^\partial\le e^m E_{\widetilde w}^\partial$.
Since $e^m-1\le Cm$ under the common bounds, polarization and \eqref{eq:en:trace-comparison} give
\begin{equation}\label{eq:en:form-continuity}
 \|\Lambda_w-\Lambda_{\widetilde w}\|_{H^{1/2}/\R\to H^{-1/2}_0}\le Cm.
\end{equation}

\subsection{Logarithmic radii and local development}

A face function $v$ has \emph{end trace} $B\in C(S^1)$ if $v(F)-B(\zeta_F)\to0$ as $F$ leaves every finite face set. Then $v(F)-B(z/|z|)\to0$ uniformly for $z\in F$ as $|z|\to1$. Indeed, the faces escape and \eqref{eq:ref:depth}--\eqref{eq:en:depth} give $|z-\zeta_F|\lesssim_\eta\delta(z)$.

Orient the edges of $F$ with $F$ on the left.
For radii $\rho_F=\rho_F^*e^{v(F)}$ we have $\log(\rho_G/\rho_F)=x_e^*+\nabla_ev$.
To form a triangle, the three angles $A_{\Delta_e}(x_e^*+\nabla_ev)$ must sum to $\pi$, as for $v=0$.

Set $\lambda=\csc\min\{\eta,\pi/3\}$. For $0<\Delta\le\pi-\eta$,
$(\log a_\Delta)'(x)=-\sinh x/(\cosh x+\cos\Delta)$ has absolute value at most $1$ for $\Delta\le\pi/2$ and $\csc\Delta$ otherwise.
Since $\sin^2 A_\Delta(x)=e^x\sin\Delta\,a_\Delta(x)$, for $x,s\in\R$ we have
\begin{equation}\label{eq:sc:coefficient-bounds}
 |(\log a_\Delta)'(x)|,\ |\partial_x\log\sin A_\Delta(x)|\le\lambda,\qquad e^{-\lambda|s|}\le\frac{a_\Delta(x+s)}{a_\Delta(x)}\le e^{\lambda|s|}.
\end{equation}

\begin{proposition}\label{prop:scalar-selection}
Each real $B\in C(S^1)$ is the end trace of a unique bounded solution $v_B$ of
\begin{equation}\label{eq:sc:radius-equation}
 \sum_{G\sim F}A_{\Delta_e}(x_e^*+\nabla_ev_B)=\pi .
\end{equation}
For real $B,B'\in C(S^1)$,
\begin{align}
 \|v_B-v_{B'}\|_\infty&=\|B-B'\|_\infty,\label{eq:sc:sup-estimates}\\
 E_{a^*}(v_B)&\le C_{\chi_0}e^{2\lambda\operatorname{osc}B}E_\U(B)
 \quad\text{if }B\in H^{1/2}(S^1).\label{eq:sc:energy-selection}
\end{align}
\end{proposition}
\begin{proof}
\emph{Finite solutions.} Put $M=\|B\|_\infty$, $h_F=P_B(c_F)$ and $I=[\min B,\max B]$.
Exhaust $\mathcal D$ by finite sets, prescribing $v=h$ outside the $N$th set.
The sum in \eqref{eq:sc:radius-equation} decreases strictly in $v(F)$ and increases in each neighboring value.
Since constants solve the equation, neighboring values determine a unique $v(F)$ between their extremes.
Starting at $\min B$, update all free faces simultaneously.
The iterates are nondecreasing and stay in $I$. By continuity their limit $v^N$ solves the equations on the free faces.

\emph{Boundary control.} We bound $e^{\pm\lambda v^N}$ by affine functions of the centers.
For either sign of $s$, integrating \eqref{eq:sc:coefficient-bounds} gives $1-e^{-\lambda s}\le\lambda[A_\Delta(x+s)-A_\Delta(x)]/a_\Delta(x)\le e^{\lambda s}-1$.
At each free face take $x=x_e^*$ and $s=\nabla_ev^N$, multiply by $a_e^*$ and sum.
The equations for $v^N$ and $0$ cancel the middle terms, so $e^{\pm\lambda v^N}$ are $a^*$-subharmonic there.
For $\varepsilon>0$ and $\zeta\in S^1$, uniform continuity of $B$ gives
\begin{equation*}
 H_\pm(z)=e^{\pm\lambda B(\zeta)}+\varepsilon+C_\varepsilon(1-\operatorname{Re}(z\bar\zeta))
 \ge e^{\pm\lambda B(z)}\qquad(z\in S^1)
\end{equation*}
with $C_\varepsilon$ independent of $\zeta$.
Jensen's inequality for the Poisson integral gives $H_\pm(c_F)\ge e^{\pm\lambda h_F}$.
Since $H_\pm(c_F)$ is $a^*$-harmonic by \eqref{eq:en:center-harmonic}, comparison with the prescribed values gives $H_\pm(c_F)\ge e^{\pm\lambda v^N(F)}$ everywhere.
Taking $\zeta=\zeta_F$ gives $|v^N(F)-B(\zeta_F)|\le e^{\lambda M}(\varepsilon+C_\varepsilon\delta_F)/\lambda$.
Every diagonal limit solves the equation and has end trace $B$ since $\delta_F\to0$ off finite sets.

\emph{Comparison.} Wherever two functions solve \eqref{eq:sc:radius-equation}, their difference is harmonic for positive symmetric weights obtained by averaging the even function $A'_{\Delta_e}$ between the two arguments.
The maximum principle gives uniqueness for the finite problem.
For bounded solutions $v,v'$ with end traces $B,B'$ we have $\min(B-B')\le v-v'\le\max(B-B')$.
Otherwise $v-v'$ would attain an extremum, hence be constant, contradicting its end trace.
Thus $v_B$ is unique and $v^N\to v_B$ pointwise.
Approaching extrema of $B-B'$ along radii gives \eqref{eq:sc:sup-estimates}.

\emph{Energy.} For $B\in H^{1/2}$ let $a^N$ be the weights averaged between $v^N$ and $0$.
With $D=e^{\lambda\operatorname{osc}B}$, \eqref{eq:sc:coefficient-bounds} gives $D^{-1}a^*\le a^N\le Da^*$.
Testing $a^N$-harmonicity of $v^N$ on the free faces against $v^N-h$ gives $E_{a^N}(v^N)\le E_{a^N}(h)$.
Weight comparison and Lemma~\ref{lem:harmonic-sampling} give $E_{a^*}(v^N)\le D^2E_{a^*}(h)\le D^2 C_{\chi_0} E_\U(B)$.
Fatou's lemma gives \eqref{eq:sc:energy-selection}.
\end{proof}

For real $B\in C(S^1)$ take the same averages for $0$ and $v_B$, writing
\begin{equation}\label{eq:sc:averaged-weights}
\bar a_e^B=\int_0^1a_{\Delta_e}(x_e^*+t\nabla_ev_B)\,dt,\qquad
\bar w_e^B=(2\bar a_e^B)^{-1}.
\end{equation}
Put $Q_B=\sup_{F\sim G}|\nabla_ev_B|\le\operatorname{osc}B$ and write $\Lambda_B=\Lambda_{\bar w^B}$.
Applying \eqref{eq:sc:coefficient-bounds} under the integral and using comparison in Proposition~\ref{prop:scalar-selection} gives
\begin{equation}\label{eq:sc:weight-continuity}
 \left|\log\frac{\bar w_e^B}{\bar w_e^{B'}}\right|
 \le\lambda|\nabla_e(v_B-v_{B'})|\le\lambda\operatorname{osc}(B-B').
\end{equation}
For $B'=0$ the first bound gives $e^{-\lambda Q_B}w^*\le\bar w^B\le e^{\lambda Q_B}w^*$.
Thus \eqref{eq:en:form-continuity} makes $B\mapsto\Lambda_B$ locally Lipschitz from $C(S^1)$ into $\mathcal L(H^{1/2},H^{-1/2})$.

\begin{proposition}\label{prop:local-development}
	There is a unique orientation-preserving local PL homeomorphism \(F_B:\U\to\C\) with \(F_B(0)=0\), \(F_B(L)>0\), prescribed opposite-angle sums \(\Delta_e\), and face circumradii \(\rho_F(B)=\rho_F^*e^{v_B(F)}\). Also \(F_0=\mathrm{id}\).
\end{proposition}

\begin{proof}
Write $\rho_F=\rho_F(B)$. Across $e=F\cap G$ assign $\alpha_{F,e}=A_{\Delta_e}(\log(\rho_G/\rho_F))$ opposite $e$ in $F$.
The radius equation makes these angles sum to $\pi$ on each face. The sine law gives the shared length
\begin{equation}\label{eq:sc:shared-length}
\ell_e(B)=2\rho_F\sin\alpha_{F,e}=2\rho_G\sin\alpha_{G,e}.
\end{equation}
To find the direction of $e=i\to j$, take $F$ on the left.
By \eqref{eq:sc:averaged-weights}, $2\bar a_e^B\nabla_ev_B$ is twice the angle change opposite $e$ in $F$. These increments reverse sign with $e$ and sum to zero around each face.
Simple connectivity therefore gives a real angular potential
\begin{equation}\label{eq:boundary:angular}
\omega_j-\omega_i=2\bar a_e^B\nabla_ev_B,\qquad \omega_{v_0}+\omega_{v_1}=0.
\end{equation}
Rotate the reference edge $i\to j$ by $(\omega_i+\omega_j)/2$ and give it length $\ell_e(B)$. Reversing $e$ negates the vector.
In a positive face $ijk$, the rotation of $ik$ minus that of $ij$ is $(\omega_k-\omega_j)/2$, the required angle change at $i$.
Thus the vectors form the positively oriented triangle of \eqref{eq:sc:shared-length}.

Set $F_B(0)=0$, sum the vectors along edge paths and extend affinely. By \eqref{eq:boundary:angular}, $F_B(L)>0$.
Vertex flatness gives one full turn at each vertex as in the \hyperref[par:covered-chords]{chord construction}, hence a local homeomorphism.
Radii and labels determine angles and lengths. The normalized edge therefore determines each successive triangle, and $F_0=\mathrm{id}$.
At each vertex the finite path sums for $F_B$ and $\omega$ depend continuously on $B$ in the uniform norm.
\end{proof}

For the boundary reparametrization we seek coordinates on $\U$ making $F_B$ holomorphic.
This requires distortion bounds even on thin faces.
Compare two nondegenerate Euclidean triangle metrics $0,1$ on $F$ and its neighbors $G_j$ across sides $j=1,2,3$.
Each metric agrees on shared sides and both give the same opposite-angle sums $\Delta_j\le\pi-\eta$.
Orient both copies of $F$ positively. At a largest angle in metric $0$, number the two sides $1,2$ in positive order. Rotate the second copy to align side $1$.
Put $h_H=\log(\rho_H^{(1)}/\rho_H^{(0)})$ and $t_j=h_{G_j}-h_F$.
Use Euclidean operator norms and write $K(M)=\|M\|\,\|M^{-1}\|$.

\begin{lemma}\label{lem:face-matrix}
The affine map from the first triangle to the second has differential \(e^{h_F}M_F(\mathbf t)\) with \(M_F:\R^3\to\R^{2\times2}\) smooth and \(M_F(0)=I\).

On every box \(\|\mathbf t\|_\infty\le Q\),
\begin{equation}\label{eq:sc:matrix-bounds}
 \|M_F\|\le2\lambda e^{\lambda Q},\qquad \det M_F\ge e^{-3\lambda Q},\qquad
 K(M_F)\le4\lambda^2e^{3\lambda Q}.
\end{equation}
Write \(M_F(\mathbf t)z=m_F^+(\mathbf t)z+m_F^-(\mathbf t)\overline z\) in complex coordinates. The first derivatives of $M_F$ and $m_F^-/m_F^+$ are bounded by $C_{\eta,Q}$ on this box, uniformly in $F$ and the first metric. In particular, $\|M_F(\mathbf t)-I\|\le C_{\eta,Q}\|\mathbf t\|_\infty$.
\end{lemma}

\begin{proof}
In metric $0$ let $E=[e_1,e_2]$ have unit columns along sides $1,2$ from the chosen corner.
Put $x_j=\log(\rho_{G_j}^{(0)}/\rho_F^{(0)})$, $A_j=A_{\Delta_j}$.
Form $E'$ by rotating $e_2$ through $A_3(x_3+t_3)-A_3(x_3)$ and set
\begin{equation*}
 s_j=\frac{\sin A_j(x_j+t_j)}{\sin A_j(x_j)},\qquad M_F=E'\operatorname{diag}(s_1,s_2)E^{-1}.
\end{equation*}
By the sine law, side $j$ is multiplied by $e^{h_F}s_j$, so the differential is $e^{h_F}M_F$.
For every $\mathbf t\in\R^3$, $\det E'=s_3\det E$ and hence $\det M_F=s_1s_2s_3$.
The angle between $e_1,e_2$ lies in $[\pi/3,\pi-\eta]$, so $\|E^{-1}\|\le\sqrt2\lambda$.
Since $\|E'\|\le\sqrt2$,
\begin{equation*}
 \|M_F\|\le2\lambda\max(s_1,s_2),\qquad
 K(M_F)=\frac{\|M_F\|^2}{\det M_F}
 \le4\lambda^2\frac{\max(s_1,s_2)}{s_3\min(s_1,s_2)}.
\end{equation*}
By \eqref{eq:sc:coefficient-bounds}, $e^{-\lambda Q}\le s_j\le e^{\lambda Q}$, giving \eqref{eq:sc:matrix-bounds}.

Differentiation uses $|s_j'|\le\lambda e^{\lambda Q}$ and $|A_3'|\le\tfrac12\cot(\eta/2)\le\lambda$. Since $|m_F^+|^2-|m_F^-|^2=\det M_F\ge e^{-3\lambda Q}$, the quotient has the same uniform derivative control. Integration from $M_F(0)=I$ gives the last estimate.
\end{proof}

For $F_B$, both $h_F=v_B(F)$ and $\mathbf t_F=(v_B(G_j)-v_B(F))_j$ are bounded.
Integrating the differential bound along segments gives a Lipschitz extension to the closed disk with trace $\widehat\Gamma_B=F_B|_{S^1}$.
\begin{proposition}\label{prop:intrinsic-coefficient}
There is a unique factorization $F_B=J_B\circ q_B$ with $q_B:\U\to\U$ a quasiconformal homeomorphism fixing zero and $J_B$ holomorphic with $J_B'(0)>0$.
Both maps extend continuously to $\overline\U$.
The Beltrami coefficient $\mu_B$ of $q_B$ satisfies
\begin{equation}\label{eq:sc:intrinsic-coefficient}\mu_B|_F=m_F^-(\mathbf t_F)/m_F^+(\mathbf t_F)=(\bar\partial F_B/\partial F_B)|_F.\end{equation}
The map $B\mapsto\mu_B$ from $C(S^1;\R)$ to the open unit ball of $L^\infty(\U)$ is locally Lipschitz.
If $B_n\to B$ uniformly, then $q_{B_n}^{\pm1}\to q_B^{\pm1}$ uniformly on $\overline\U$ and $q_{B_n}\to q_B$ in $H^1(\U)$.
\end{proposition}
\begin{proof}
Postcomposition by an orientation-preserving similarity preserves the Beltrami coefficient, so the aligned matrix gives \eqref{eq:sc:intrinsic-coefficient} almost everywhere.
The matrix derivative bound and \eqref{eq:sc:sup-estimates} give local Lipschitz continuity of $B\mapsto\mu_B$.

Let $\widehat q_B$ be the quasiconformal self-map of $\U$ with coefficient $\mu_B$ fixing $0,1$ \cite[Theorem~6]{AB1960}.
By \eqref{eq:sc:matrix-bounds}, $K(\widehat q_B)\le4\lambda^2e^{3\lambda Q_B}$.
For $B_n\to B$ uniformly, $\mu_{B_n}\to\mu_B$ in $L^\infty$ with a common bound $k<1$.
The disk corollary to Theorem~8 with the norm of \S4.4 \cite[pp.~397, 399]{AB1960} gives $\widehat q_{B_n}\to\widehat q_B$ in the H\"older seminorm of exponent $1-2/p$ and $\partial\widehat q_{B_n}\to\partial\widehat q_B$ in $L^p(\U)$ for some $p>2$.
The common value at zero gives uniform convergence on $\overline\U$, also for the inverses since the limit is a homeomorphism.
The Beltrami equation gives $\bar\partial\widehat q_{B_n}\to\bar\partial\widehat q_B$ in $L^2$, hence strong $H^1$ convergence.

Since the inverses converge uniformly and $F_B$ varies continuously on finite subcomplexes, $\widehat J_B=F_B\circ\widehat q_B^{-1}$ varies locally uniformly.
Each $\widehat J_B$ is a local homeomorphism, holomorphic by \cite[Theorem~5(vii)]{AB1960} and continuous on $\overline\U$.
The nonzero derivative $\widehat J_B'(0)$ varies continuously by Cauchy's formula.
Disk solutions fixing zero differ by a rotation. Thus $q_B=\widehat q_B\,\widehat J'_B(0)/|\widehat J'_B(0)|$ gives the unique normalization and preserves both convergences.
For $K\ge K(q_B)$, Mori's estimate for $q_B$ and its inverse \cite[pp.~156--157]{Mori1956} gives
\begin{equation}\label{eq:sc:mori}|q_B(z)-q_B(w)|+|q_B^{-1}(z)-q_B^{-1}(w)|\le32|z-w|^{1/K},\qquad z,w\in\overline\U.\qedhere\end{equation}
\end{proof}

\section{The boundary matching equation}\label{sec:flux}

\subsection{The developed boundary}

To compute the tangent to $\widehat\Gamma_B$, we need the Sobolev trace of $\omega$.
By \eqref{eq:boundary:angular}, $\bar w_e^B\nabla_e\omega=\nabla_ev_B$, so $E_{\bar w^B}(\omega)=2E_{\bar a^B}(v_B)$.
For continuous $B$ this energy is finite if $B\in H^{1/2}$ by \eqref{eq:sc:energy-selection} and \eqref{eq:sc:weight-continuity}. For the converse take $w=\bar w^B$, $v=v_B$ in the following lemma.

\begin{lemma}[Discrete Stokes formula]\label{lem:angular-stokes}
Let $w\asymp w^*$ be positive.
Suppose real vertex and face functions $\omega,v$ satisfy $w_e\nabla_e\omega=\nabla_ev$ and $E_w(\omega)<\infty$.
If $v$ has continuous end trace $b$, then $b\in H^{1/2}$ and the PL interpolant $\omega\in H^1(\U)$ minimizes $E_w$ over $u\in\mathcal V_*$ with $\operatorname{Tr}u=\operatorname{Tr}\omega$.
Moreover
\begin{equation}\label{eq:boundary:stokes}\Lambda_w\operatorname{Tr}\omega=-\partial_\theta b,\qquad E_\U(b)\le C E_w(\omega),\end{equation}
where $C$ depends only on $\eta$ and the weight comparison bounds.
\end{lemma}

\begin{proof}
The increments $\nabla_ev$ telescope around each vertex, so $\omega$ is $w$-harmonic. By Theorem~\ref{thm:trace-space}, $\omega\in H^1$ and its $E_w$-orthogonality to finite hat sums extends to the trace kernel, proving minimality.

To compute the flux, take smooth $\psi$, put $\Psi=P_\psi$ and set $V(z)=v(F)$ for any one face $F$ containing $z$.
For generic $0<r<1$ sum $v(F)\int_{\partial(F\cap r\U)}d\Psi=0$ over the finitely many faces meeting $r\U$.
The edge $e=i\to j$ is positively oriented for $F$ on the left and negatively for $G$. Moving the edge integrals to the right gives
\begin{equation*}
 \int_{rS^1}V\,d\Psi=\sum_e(v(G)-v(F))\int_{e\cap r\U}d\Psi .
\end{equation*}
As $r\uparrow1$, the end trace gives $V(r\cdot)\to b$ uniformly.
The gradient $\nabla\Psi$ is bounded. For $w\le C_ww^*$, Cauchy--Schwarz and \eqref{eq:en:kites} give
$\sum_e\ell_e|\nabla_e v|\le(2\pi C_w E_w(\omega))^{1/2}$.
Since $\int_e d\Psi=\nabla_e I_T\Psi$ and $I_T\Psi$ extends $\psi$ with finite energy, dominated convergence gives
\begin{equation*}
 -\langle\partial_\theta b,\psi\rangle=\int_{S^1}b\,d\psi=E_w(\omega,I_T\Psi)=\langle\Lambda_w\operatorname{Tr}\omega,\psi\rangle .
\end{equation*}
Cauchy--Schwarz for the trace form and \eqref{eq:en:trace-comparison} bound $|\langle\partial_\theta b,\psi\rangle|^2$ by $CE_w(\omega)E_\U(\psi)$.
Fourier duality gives $b\in H^{1/2}$ and $E_\U(b)\le CE_w(\omega)$.
\end{proof}

\begin{lemma}\label{lem:actual-boundary-derivative}
Let $B\in C(S^1)\cap H^{1/2}$ and normalize $\omega$ by \eqref{eq:boundary:angular}. Then $\widehat\Gamma_B\in H^1(S^1)$ and
\begin{equation}\label{eq:reconstruction:general-boundary}
\frac{d}{d\theta}\widehat\Gamma_B(e^{i\theta})=ie^{i\theta}e^{B(\theta)+i\operatorname{Tr}\omega(\theta)}\quad\text{a.e.}
\end{equation}
Its length with multiplicity is $\int_0^{2\pi}e^B\,d\theta$.
If $\operatorname{Tr}\omega$ has a continuous representative, $\widehat\Gamma_B$ is $C^1$ and the identity holds everywhere for that representative.
\end{lemma}

\begin{proof}
Let $m_e$ be the midpoint of the side of $F$ aligned in Lemma~\ref{lem:face-matrix}.
The endpoint values of $\omega$ average to $\omega(m_e)$, the rotation of this side. Thus
$DF_B|_F=e^{v_B(F)+i\omega(m_e)}M_F(\mathbf t_F)$, with complex scalars acting by multiplication.
By \eqref{eq:boundary:angular}, $\operatorname{osc}_F\omega\le\cot(\eta/2)\|\mathbf t_F\|_\infty$. The matrix estimate thus gives for $0\ne z\in\Int F$
\begin{equation*}
 \big\|DF_B(z)-e^{B(z/|z|)+i\omega(z)}\big\|
 \lesssim_{\eta,\|B\|_\infty}\|\mathbf t_F\|_\infty+|v_B(F)-B(z/|z|)|.
\end{equation*}
The end trace gives $v_B(F)-B(z/|z|)\to0$ uniformly near $S^1$. Comparing adjacent faces at a shared vertex cancels the $B$ term, giving $\|\mathbf t_F\|_\infty\to0$ uniformly.

For $0<r<1$, $\partial_\theta F_B(re^{i\theta})=DF_B(re^{i\theta})(ire^{i\theta})$ except at finitely many edge intersections.
Since $\omega(r\cdot)\to\operatorname{Tr}\omega$ in $L^2$ and $|e^{it}-e^{iu}|\le|t-u|$, these derivatives converge in $L^2$ to the right side of \eqref{eq:reconstruction:general-boundary}.
Uniform convergence of $F_B(r\cdot)$ identifies this limit as the weak derivative of $\widehat\Gamma_B$.
\end{proof}

\subsection{Boundary flux and the matching operator}\label{sec:boundary}

By uniqueness $v_{B+c}=v_B+c$, so \eqref{eq:boundary:angular} leaves $\omega$ unchanged. Thus $F_{B+c}=e^cF_B$ and $q_{B+c}=q_B$.
We may therefore match tangents using $b=B-\operatorname{mean}B$ in the real mean-zero subspace $X_0$ of $C(S^1)$ with the uniform norm.

Fix a target map $\Phi$ univalent near $\overline\U$ and put $\Omega=\Phi(\U)$, $p=\Phi(0)$.
Since $F_b=J_b\circ q_b$, we compare $\widehat\Gamma_b$ with $\Gamma_b=(\Phi\circ q_b)|_{S^1}$ at the same $e^{i\theta}$.

Choose an increasing lift $\varphi_b$ of $q_b|_{S^1}$, so $q_b(e^{i\theta})=e^{i\varphi_b(\theta)}$.
Using a holomorphic logarithm of $\Phi'$ near $\overline\U$, write $g_\Phi(t)=\operatorname{Im}\log\Phi'(e^{it})$.
Relative to $ie^{i\theta}$, the positive unit tangent $\tau_\Omega$ to $\partial\Omega$ has phase $h_b$ given by
\begin{equation*}
 h_b=\varphi_b-\theta+g_\Phi(\varphi_b),\qquad ie^{i\theta}e^{ih_b}=\tau_\Omega(\Gamma_b(e^{i\theta})).
\end{equation*}
The quotient $q_b(z)\Phi'(q_b(z))/z$ has winding number zero on $1/2\le|z|\le1$ since $q_b$ preserves orientation and fixes zero and $\Phi'$ has a logarithm.
Its continuous logarithm lies in $H^1$ by Proposition~\ref{prop:intrinsic-coefficient} and the chain rule. The imaginary part has outer trace $h_b\in H^{1/2}$ up to a constant.

\begin{figure}[!htbp]
\centering
\includegraphics[clip]{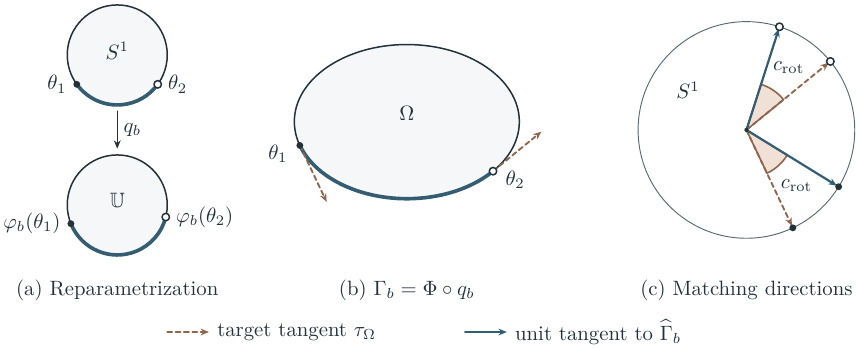}
\caption{Boundary tangent matching by a common rotation.}
\label{fig:boundary-matching}
\end{figure}

Suppose $b\in X_0\cap H^{1/2}$. By Lemma~\ref{lem:actual-boundary-derivative}, the tangents agree up to a common rotation (Figure~\ref{fig:boundary-matching}) precisely when $\operatorname{Tr}\omega-h_b=c_{\mathrm{rot}}$ modulo $2\pi$ a.e.
The integer-valued $H^{1/2}$ function $(\operatorname{Tr}\omega-h_b-c_{\mathrm{rot}})/(2\pi)$ is then constant a.e. by \cite[Corollary~1]{Brezis2002} applied on overlapping arcs.
Since $\Lambda_b$ annihilates constants, \eqref{eq:boundary:stokes} gives $\Lambda_bh_b=-\partial_\theta b$.

As $b$ has mean zero, integration gives
\begin{equation}\label{eq:boundary:operator}
 b=\mathcal S_\Phi(b),\qquad \mathcal S_\Phi(b)=-\mathcal I\Lambda_bh_b,
\end{equation}
where $\mathcal I:H^{-1/2}_0\to H^{1/2}_0$ takes the mean-zero primitive.
The right side of \eqref{eq:boundary:operator} defines $\mathcal S_\Phi:X_0\to H^{1/2}_0$ since $h_b\in H^{1/2}$ for every $b\in X_0$.
Changing the lift or logarithm, or postcomposing $\Phi$ with an orientation-preserving similarity, adds only a constant to $h_b$.

For degree we need a common modulus of continuity for $\mathcal S_\Phi(b)$ on bounded sets in $X_0$.
On $S^1=\R/(2\pi\mathbb Z)$ use angular distance $d_{S^1}$ and the H\"older seminorm $[h]_\gamma=\sup_{s\ne t}|h(s)-h(t)|/d_{S^1}(s,t)^\gamma$ for $0<\gamma\le1$, so $[h]_1$ is the Lipschitz seminorm.

If $Q_b\le Q$, then \eqref{eq:sc:matrix-bounds} gives $K(q_b)\le K:=4\lambda^2e^{3\lambda Q}$.
By \eqref{eq:sc:mori}, $q_b$ maps any arc of length $\ell\le\pi$ to an arc of Euclidean diameter at most $32\ell^{1/K}$.
The increment of $\varphi_b$ is the length of this image arc, at most $32\pi\ell^{1/K}$ since each half has length at most $\pi/2$ times its chord length.
Hence $[h_b]_{\gamma_0/K}\le C_K(1+[g_\Phi]_{\gamma_0})$ for $0<\gamma_0\le1$.

For the primitive we apply the next estimate with $E=E^\partial_{\bar w^b}$ and $h=h_b$.

Let $E$ be a nonnegative closed symmetric Markov form on $L^2(S^1)$ satisfying
\begin{equation}\label{eq:flux-form-bound}
 H^{1/2}\subset\operatorname{Dom}(E),\qquad E(h)\le CE_\U(h)\quad(h\in H^{1/2}).
\end{equation}
Polarization gives $\Lambda_E:H^{1/2}/\R\to H^{-1/2}_0$ with $\langle\Lambda_Eh,\psi\rangle=E(h,\psi)$. Put $V(E,h)=\mathcal I\Lambda_Eh$.

\begin{lemma}\label{lem:flux}
For $h\in C^{0,\gamma}(S^1)\cap H^{1/2}(S^1)$, $0<\gamma\le1$, the mean-zero primitive $V=V(E,h)$ is continuous and satisfies
\begin{equation}\label{eq:flux-primitive}V'=\Lambda_Eh,\qquad \operatorname{osc}V\le CC_\gamma[h]_\gamma .\end{equation}
For $0<\ell=d_{S^1}(x,y)<\ell_0$, with $\ell_0$ universal,
\begin{equation}\label{eq:flux-modulus}|V(y)-V(x)|\le CC_\gamma[h]_\gamma\left(\ell^{\gamma/2}+\frac1{\log(e/\ell)}\right).\end{equation}

For fixed $\gamma$ and bounded $C,[h]_\gamma$, the primitives are precompact in $C(S^1)$.
Suppose $E_n,h_n$ satisfy these bounds and $\Lambda_{E_n}\to\Lambda_E$ in operator norm.
If $h_n\rightharpoonup h$ in $H^{1/2}/\R$, then $V(E_n,h_n)\to V(E,h)$ uniformly.
If $h_n\to h$ strongly in $H^{1/2}/\R$, the primitives also converge in $H^{1/2}$.
\end{lemma}
\begin{proof}
To integrate the flux over arcs we approximate $E$ by bounded forms, since arc indicators may lie outside its domain.
For the nonnegative self-adjoint operator $A$ of $E$, put $P_t=(I+tA)^{-1}$ and $E_t(f,g)=t^{-1}\langle f,(I-P_t)g\rangle$.
The Markov resolvents give $E_t\le E$ and $E_t(f,g)\to E(f,g)$ for $f,g\in\operatorname{Dom}(E)$ as $t\downarrow0$ \cite[Lemma~1.3.4 and Theorem~1.4.1]{FOT2011}.
Since \eqref{eq:flux-form-bound} gives $E(1)=0$, we have $P_t1=1$.
By \cite[Lemma~1.4.1]{FOT2011}, there is a symmetric measure $J_t$ with marginals $t^{-1}d\theta$ such that $t^{-1}\langle f,P_tg\rangle=\iint f(x)g(y)\,dJ_t(x,y)$.
Thus
\begin{equation}\label{eq:flux-jump}E_t(f,g)=\tfrac12\iint(f(x)-f(y))(g(x)-g(y))\,dJ_t(x,y).\end{equation}
The mean-zero primitive $V_t=\mathcal I[t^{-1}(I-P_t)h]$ is absolutely continuous.
By symmetry the increment over a positively oriented arc $I$ is $E_t(h,\mathbf1_I)=\int_{I\times I^c}(h(x)-h(y))\,dJ_t$.
Set $\ell=|I|$, $r=\sqrt\ell$, with $\ell<r/8$ and $2r<\pi/2$.
For $(x,y)\in I\times I^c$ write $d=d_{S^1}(x,y)$.

\emph{Near pairs.} Split $0<d\le r$ into scales $\rho/2<d\le\rho$ with $\rho=2^{-j}r$, $j\ge0$.
The shorter arc from $x$ to $y$ crosses an endpoint $a$ of $I$.
In signed angular coordinates $u$ about $a$, put $g_a(u)=(u/\rho)\chi(u/\rho)$, where $\chi$ is smooth, supported in $[-2,2]$ and equal to one on $[-1,1]$.
On this arc $g_a$ is linear, so $|g_a(x)-g_a(y)|=d/\rho>1/2$.
By Cauchy--Schwarz on Fourier coefficients, $E_\U(g_a)\le\|g_a\|_2\|g_a'\|_2\lesssim1$.
Apply \eqref{eq:flux-jump} to both endpoint functions. Since $E_t(g_a)\le CE_\U(g_a)$, the $J_t$-mass at each scale is $O(C)$.
The near pairs therefore contribute $O(C[h]_\gamma\sum_{j\ge0}(2^{-j}r)^\gamma)=O_\gamma(C[h]_\gamma r^\gamma)$.

\emph{Far pairs.} If $d>r$, the chord distances from $x,y$ to the arc midpoint are respectively at most $\ell/2$ and at least $(2/\pi)(r-\ell/2)>r/4$.
Take the logarithmic cutoff in the plane about that midpoint, equal to $1$ within radius $\ell$ and $0$ beyond $r/4$. Its trace $k$ on $S^1$ separates these pairs.
The Dirichlet principle and the energy of the cutoff give $E_t(k)\le CE_\U(k)\le 2\pi C/\log(r/(4\ell))$.
By symmetry the far contribution is at most $(\operatorname{osc}h)E_t(k)$, where $\operatorname{osc}h\le\pi^\gamma[h]_\gamma$.

This proves \eqref{eq:flux-modulus} for $V_t$ and, by subdivision, the oscillation bound in \eqref{eq:flux-primitive}.
The common modulus and mean zero give precompactness in $C(S^1)$.
As $t\downarrow0$, form convergence gives $V_t'\to\Lambda_Eh$ in distributions, identifying every limit as $V(E,h)$.

By boundedness of $\mathcal I$, $\mathcal I\Lambda_{E_n}\to\mathcal I\Lambda_E$ in operator norm. Hence the primitives inherit weak or strong convergence in $H^{1/2}_0$ from the data. Precompactness gives uniform convergence in both cases.
\end{proof}

\begin{proposition}\label{prop:boundary-operator}
For each target map $\Phi$, $\mathcal S_\Phi:X_0\to X_0$ maps bounded sets into relatively compact sets.
If $b_n\to b$ uniformly in $X_0$ and target maps $\Phi_n\to\Phi$ in $C^2(\overline\U)$, then $\mathcal S_{\Phi_n}(b_n)\to\mathcal S_\Phi(b)$ uniformly and in $H^{1/2}$.
A $C^2$-continuous path $(\Phi_t)_{t\in[0,1]}$ of target maps gives a compact homotopy in $X_0$.
If \([g_\Phi]_{\gamma_0}\le H\), \(0<\gamma_0\le1\), and \(Q_b\le Q\), then \(\|\mathcal S_\Phi(b)\|_\infty\le C_{\eta,Q,\gamma_0,H}\).
\end{proposition}

\begin{proof}
For $Q_b\le Q$, \eqref{eq:sc:weight-continuity} and minimization give $E^\partial_{\bar w^b}\le e^{\lambda Q}E^\partial_{w^*}\le C_{\eta,Q}E_\U$.
Apply Lemma~\ref{lem:flux} to $\mathcal S_\Phi(b)=-V(E^\partial_{\bar w^b},h_b)$. The estimate for $[h_b]_{\gamma_0/K}$ and mean zero give the supremum bound.

Bounded inputs give a common $Q$ since $Q_b\le\operatorname{osc}b$.
On $C^2$-compact target families $[g_\Phi]_1$ is bounded since $g_\Phi'(t)=\operatorname{Re}(e^{it}\Phi''(e^{it})/\Phi'(e^{it}))$.
Lemma~\ref{lem:flux} gives joint precompactness in $X_0$.

If $b_n\to b$ uniformly and $\Phi_n\to\Phi$ in $C^2$, the quotients $q_{b_n}(z)\Phi_n'(q_{b_n}(z))/z$ converge uniformly and in $H^1$ on $1/2\le|z|\le1$ by Proposition~\ref{prop:intrinsic-coefficient} and the chain rule.
The ratios to the limiting quotient tend uniformly to one. Adding their principal logarithms to a fixed logarithm of the limit gives convergence in both norms.
The imaginary parts on $S^1$ represent the phases modulo constants and converge in $H^{1/2}$. They share a $1/K$-H\"older bound since $\|\Phi_n''/\Phi_n'\|_{L^\infty(\U)}$ stays bounded.
Operator norm continuity of $\Lambda_b$ after \eqref{eq:sc:weight-continuity} and Lemma~\ref{lem:flux} give both asserted convergences.
\end{proof}

\subsection{Reconstruction from a fixed point}\label{sec:reconstruction}

For the degree argument in Section~\ref{sec:index}, suppose $b=s\mathcal S_\Phi(b)$ with $b\in X_0$, $0\le s\le1$.
Then $b\in H^{1/2}_0$. Distributional differentiation and \eqref{eq:boundary:stokes} give $\Lambda_b(\operatorname{Tr}\omega-sh_b)=0$.
By \eqref{eq:en:trace-comparison} only constants have zero flux. Thus for some $c_{\mathrm{rot}}\in\R$,
\begin{equation}\label{eq:reconstruction:phase}\operatorname{Tr}\omega=sh_b+c_{\mathrm{rot}}\quad\text{a.e.}\end{equation}
Since $h_b$ is continuous, Lemma~\ref{lem:actual-boundary-derivative} gives a $C^1$ developed boundary.
Taking $s=1$ proves that for $b\in X_0\cap H^{1/2}$, tangent matching up to rotation is equivalent to \eqref{eq:boundary:operator}.

\begin{proposition}\label{prop:reconstruction}
If $b=\mathcal S_\Phi(b)$, then $f=\Phi\circ q_b\circ f_*$ is a full straight realization on $\Omega$ with $f(v_0)=p$, and
	\begin{equation}\label{eq:reconstruction:identity}
	 \Phi\circ q_b=p+
	 \bigl(\operatorname{length}(\partial \Omega)\big/\textstyle\int_0^{2\pi}e^b\,d\theta\bigr)
	 \bigl(\Phi'(0)/|\Phi'(0)|\bigr) F_b\quad\text{on }\U .
	\end{equation}
\end{proposition}

\begin{proof}
Write $\psi=\varphi_b^{-1}$, $\gamma(\theta)=\widehat\Gamma_b(e^{i\theta})$ and $j(t)=J_b(e^{it})=\gamma(\psi(t))$.
We show that $|dj|$ is proportional to $|\Phi'(e^{it})|\,dt$.
Since $\gamma'(\theta)=e^{ic_{\mathrm{rot}}+b(\theta)}\tau_\Omega(\Gamma_b(e^{i\theta}))$ and $\psi$ is increasing, $j$ has bounded variation.
Dividing the Stieltjes identity $dj=(\gamma'\circ\psi)d\psi$ by the derivative of $t\mapsto e^{ic_{\mathrm{rot}}}\Phi(e^{it})$ gives the positive measure
\begin{equation*}
 dm=\frac{e^{-ic_{\mathrm{rot}}-it}}{i\Phi'(e^{it})}\,dj
 =\frac{e^{b(\psi(t))}}{|\Phi'(e^{it})|}\,d\psi(t).
\end{equation*}
It is nonzero since $d\psi$ has mass $2\pi$.
For $z=e^{it}$ and $n\ge1$, integration by parts gives
\begin{equation*}
 \int_{S^1}z^n\,dm=-\frac{e^{-ic_{\mathrm{rot}}}}{i}\int_{S^1}j\,d\bigl(z^{n-1}/\Phi'(z)\bigr)=0
\end{equation*}
by Cauchy's theorem on inner circles and continuity of $J_b$ on $\overline\U$.
The negative moments vanish by conjugation, so density of trigonometric polynomials gives $dm=a\,dt$ with $a>0$.

Thus $dj=ae^{ic_{\mathrm{rot}}}d(\Phi|_{S^1})$. The difference $J_b-ae^{ic_{\mathrm{rot}}}\Phi$ is constant on $S^1$, hence on $\U$ by the maximum principle.
Since $J_b(0)=0$, we obtain $J_b=ae^{ic_{\mathrm{rot}}}(\Phi-p)$.
Integrating $|\Phi'|\,dm$ with $\theta=\psi(t)$ gives $a\operatorname{length}(\partial \Omega)=\int_0^{2\pi}e^b\,d\theta$. Differentiating the identity for $J_b$ at zero and using $J_b'(0)>0$ gives $e^{-ic_{\mathrm{rot}}}=\Phi'(0)/|\Phi'(0)|$.
Composing with $q_b$ gives \eqref{eq:reconstruction:identity}, so the homeomorphism $\Phi\circ q_b$ onto $\Omega$ agrees with $F_b$ up to similarity.
\end{proof}

\section{Realizations on prescribed domains}\label{sec:comparison}

\subsection{Radius comparison and a priori bounds}\label{sec:a-priori}

For bounded $[g_\Phi]_{\gamma_0}$, Proposition~\ref{prop:boundary-operator} bounds the supremum norm of a fixed point $b$ in terms of $Q_b=\sup_e|\nabla_e v_b|$.
The similarity in \eqref{eq:reconstruction:identity} preserves ratios of circumradii, so we can estimate $Q_b$ on the target.

At a boundary point $x$ nearest to $p\in H$, an \emph{aligned} exterior disk of radius $a$ has center $x+a(x-p)/|x-p|$.

\begin{lemma}\label{lem:exterior-depth}
Suppose a locally compatible family satisfies \eqref{eq:intro:gaps} and its open disks lie in $H$.
For each $C=\overline B(c,\rho)$ in the family and each disk $B(o,a)$ disjoint from $H$,
\begin{equation}\label{eq:comp:exterior-domain-radius}
 \frac{2a\rho}{|c-o|^2-\rho^2-a^2}\le\chi_0<1.
\end{equation}

Proper convex domains admit aligned exterior disks of any radius at every nearest boundary point.
For a $C^2$-compact family of regular Jordan embeddings, one radius $a>0$ works at all such points.
\end{lemma}
\begin{proof}
For $0<b<a$, $\tau_b(z)=b/(z-o)$ maps the family to locally compatible disks compactly contained in $\U$.
With $L=|c-o|^2-\rho^2$, the image of $C$ has radius $b\rho/L$ and its center has modulus $b|c-o|/L$.
For $D\Subset\U$ of hyperbolic radius $h$, write $m(D)=\tfrac12\tanh h$ as in Lemma~\ref{lem:marked-comparison}.
Then \eqref{eq:circles-radius} gives $2m(\tau_b C)=2b\rho/(L-b^2)\le\chi_0$.
We can let $b\uparrow a$ since $|c-o|\ge a+\rho$.

For convex $H$ a supporting line at $x$ is tangent to $B(p,|p-x|)$, giving aligned disks of all radii.
On the Jordan curves the outward unit normal $n(x)$ satisfies $n(x)\cdot(z-x)\le C|z-x|^2$ uniformly.
For nearby parameters this follows from Taylor's formula and the uniform lower speed bound, and otherwise from compactness and injectivity.
For $2aC<1$, $B(x+an(x),a)$ thus misses the curve and lies outside.
At a nearest point the segment from $p$ is normal, so the disk is aligned.
\end{proof}

Ratios of adjacent circumradii can tend to zero even on $\U$ (Example~\ref{par:split-disk}).
We bound the factor by which each ratio changes between two realizations of the same data.

\begin{proposition}\label{prop:geometric-qc}
Let $f_*,f$ be full straight realizations of the same data satisfying \eqref{eq:intro:gaps} on $\U$ and a proper domain $\Omega$, respectively.
Suppose either that $\Omega$ is convex or that $\Omega$ is bounded and, for some $a>0$, each site $f(v)$ has a nearest boundary point with an aligned exterior disk of radius $a$.
Write $\rho_F^*,\rho_F$ for the corresponding circumradii. Then
\begin{equation*}
 \sup_{F\sim G}\left|\log\frac{\rho_G/\rho_G^*}{\rho_F/\rho_F^*}\right|\le Q,\qquad K(f\circ f_*^{-1})\le K,
\end{equation*}
where the constants depend only on $\eta$ for convex $\Omega$ and only on $\eta,\diam(\Omega)/a$ in the second case.
\end{proposition}

\begin{proof}
For a vertex $v$ of $F$ put $p=f(v)$, $z=f_*(v)$.
With $\delta,\delta^*$ their boundary distances, we compare $\rho_F/\delta$ and $\rho_F^*/\delta^*$.

Choose an aligned exterior disk $B(o,a)$ at a boundary point nearest to $p$.
Apply $\tau_a(w)=a/(w-o)$ to the target disks, then a disk automorphism taking $\tau_a(p)$ to zero.
By Lemma~\ref{lem:source-circumdisks} the image disks lie compactly in $\U$ and $B(z,s)$ contains finitely many reference disks for $0<s<\delta^*$.
Let $m_F$ be the image radius of $C_F=\overline B(c,\rho)$.
Since $p\in\partial C_F$ and $z\in\partial C_F^*$, letting $s\uparrow\delta^*$ in \eqref{eq:comp-marked} gives
\begin{equation*}
 m_F=m(\tau_a C_F)=\frac{a\rho}{|c-o|^2-\rho^2-a^2}
 \le\frac{\rho_F^*}{\delta^*}.
\end{equation*}
By \eqref{eq:comp:exterior-domain-radius}, $2m_F\le\chi_0$.
Alignment gives $|c-o|\le\rho+\delta+a$, so
\begin{equation*}
 (1-\chi_0)\rho\le(1-2m_F)\rho
 =\frac{m_F}{a}\bigl(|c-o|^2-(a+\rho)^2\bigr)
 \le 2\delta\,\frac{\rho_F^*}{\delta^*}\left(1+\frac{\rho+\delta/2}{a}\right).
\end{equation*}
For convex $\Omega$ let $a\to\infty$. Otherwise $\rho+\delta/2\le\diam\Omega$.
Thus $\rho_F/\delta\lesssim\rho_F^*/\delta^*$.
Interchanging the domains gives the reverse bound, using arbitrarily large exterior disks for $\U$ and interior disks about $p$ in $\Omega$.

For adjacent $F,G$ use a shared vertex.
The factor $\delta/\delta^*$ cancels, leaving $\rho_F/\rho_F^*\asymp\rho_G/\rho_G^*$.
This gives $Q$ and then $K$ by Lemma~\ref{lem:face-matrix}.
\end{proof}

\begin{proposition}\label{prop:fixed-point-bound}
	For a $C^2(\overline\U)$-compact family of maps $\Phi$, each univalent near $\overline\U$, all fixed points of $\mathcal S_\Phi$ satisfy a common $C^0$ bound.
\end{proposition}

\begin{proof}
Compactness and univalence bound $\diam\Phi(\U)$ and $[g_\Phi]_1$ uniformly, and Lemma~\ref{lem:exterior-depth} gives a common exterior radius.
Applying Proposition~\ref{prop:geometric-qc} to the full realization of Proposition~\ref{prop:reconstruction} thus bounds $Q_b$.
Proposition~\ref{prop:boundary-operator} with $\gamma_0=1$ now bounds $\|b\|_\infty$.
\end{proof}

\subsection{Degree and transfer to analytic targets}\label{sec:index}

At fixed points of $s\mathcal S_{\mathrm{id}}$ the image of $F_b$ may vary.
Convexity of this image will give a uniform bound.

\begin{proposition}\label{prop:round-degree}
All solutions of $b=s\mathcal S_{\mathrm{id}}(b)$ with $0\le s\le1$ satisfy a common $C^0$ bound depending only on $\eta$. For all sufficiently large $R$,
\begin{equation}\label{eq:ind:shape-degree}
 \deg(I-\mathcal S_{\mathrm{id}},B_R^{X_0}(0),0)=1.
\end{equation}
\end{proposition}

\begin{proof}
Set $g_{\mathrm{id}}=0$.
By \eqref{eq:reconstruction:general-boundary} and \eqref{eq:reconstruction:phase}, the developed boundary has speed $e^b$ and tangent angle
$\theta_s(\theta)=(1-s)\theta+s\varphi_b(\theta)+c_{\mathrm{rot}}+\pi/2$.
The angle increases strictly through one turn, so every tangent supports the curve.
Indeed, let $d_t$ be signed distance to the tangent at $\widehat\Gamma_b(e^{it})$, positive to the left.
Along the curve this distance has derivative $e^{b(\theta)}\sin(\theta_s(\theta)-\theta_s(t))$. In one turn from $t$ it increases and then decreases to zero.

Since $F_b$ is open in $\U$, the minimum of $d_t\circ F_b$ on $\overline\U$ occurs only on $S^1$.
Thus $F_b(\U)$ lies in the interior $D$ of the intersection of the closed half-planes $d_t\ge0$.
Each boundary value lies on its own tangent, so $F_b(S^1)$ misses $D$.
Hence $F_b:\U\to D$ is a proper local homeomorphism, and the covering has one sheet by convexity.

For the full straight realization $F_b\circ f_*$ on $D$, Proposition~\ref{prop:geometric-qc} bounds $Q_b$ independently of $D$.
Proposition~\ref{prop:boundary-operator} then bounds $\|b\|_\infty=s\|\mathcal S_{\mathrm{id}}(b)\|_\infty$ in terms of $\eta$.
On every sufficiently large ball about zero the compact homotopy $s\mathcal S_{\mathrm{id}}$ has no boundary fixed points. Homotopy invariance from $s=0$ gives \eqref{eq:ind:shape-degree} \cite[\S\S1--8]{LeraySchauder1934}.
\end{proof}

\emph{Analytic targets.}
Take $\Phi$ univalent near $\overline\U$ with $\Phi(0)=p$ and $\Phi'(0)>0$.
To vary the target, join $\Psi_0(z)=p+\Phi'(0)z$ to $\Phi$ by $\Psi_s(z)=p+(\Phi(sz)-p)/s$, $0<s\le1$.
To vary the frame on the fixed target, put $\Phi_t(z)=\Phi(e^{it}z)$ for $0\le t\le2\pi$.
Both paths are continuous in $C^2(\overline\U)$ through maps univalent near $\overline\U$.
Proposition~\ref{prop:boundary-operator} gives two compact homotopies, and Proposition~\ref{prop:fixed-point-bound} excludes fixed points on $\partial B_R^{X_0}(0)$ for all large $R$.

Since $\mathcal S_{\Psi_0}=\mathcal S_{\mathrm{id}}$, Proposition~\ref{prop:round-degree} and homotopy invariance along $\Psi_s$ \cite[Theorem~2.1(iii)]{Mawhin1999} give degree one for $I-\mathcal S_\Phi$.
Since $\Phi_0=\Psi_1=\Phi$, continuation along $\Phi_t$ \cite[Theorem~2.2, p.~198]{Mawhin1999} gives a compact connected set of fixed-point pairs $(t,b)$ projecting onto $[0,2\pi]$.
By Propositions~\ref{prop:reconstruction} and~\ref{prop:intrinsic-coefficient}, $f_{t,b}=\Phi_t\circ q_b\circ f_*$ varies continuously at each vertex, giving a compact connected family of full realizations.
Since $\Phi_t'(0)=e^{it}\Phi'(0)$, \eqref{eq:reconstruction:identity} and $F_b(0)=0$, $F_b(L)>0$ give the frame $(p,e^{it})$.

\subsection{Pointed kernel compactness and arbitrary domains}\label{sec:limit}

The exterior disk radii may shrink to zero along an analytic exhaustion, so we prove compactness directly for full realizations.
The kernel of a sequence of domains $\Omega_n$ at $p$, when it exists, is the largest domain containing $p$ whose compact subsets eventually lie in $\Omega_n$.
Pointed kernel convergence $(\Omega_n,p_n)\to(\Omega,p)$ means $p_n\to p$ and each subsequence has kernel $\Omega$ at $p$.

\phantomsection\label{par:winding}\emph{Winding number.} Suppose orientation-preserving embeddings $f_n:|T|\to\C$ converge locally uniformly to an orientation-preserving embedding $f$.
For a compact $L\subset f(|T|)$ choose a compact disk $P\subset |T|$ enclosing $f^{-1}(L)$ in its interior.
The straight homotopy from $f$ to $f_n$ on $\partial P$ eventually misses $L$, so $f_n(\partial P)$ winds once positively about every point of $L$.
Thus $L\subset f_n(\Int P)$ and $f_n^{-1}(L)\subset P$.

For surjectivity we control the sites throughout $\Omega$ by extremal length and apply Proposition~\ref{prop:plane-incidence-straightening}.
\begin{theorem}\label{thm:anchored-compactness}
Fix $T,v_0$ and $\eta>0$.
Let $f_n:|T|\to\Omega_n$ be full straight realizations with $p_n=f_n(v_0)$. Suppose their labels $0<\Delta_e^{(n)}\le\pi-\eta$ converge edgewise to positive labels $\Delta$ satisfying \eqref{eq:intro:flat-excess}.
Suppose $(\Omega_n,p_n)\to(\Omega,p)$ in the pointed kernel sense, with all domains nonempty, proper and simply connected.
\begin{enumerate}
\item A subsequence converges uniformly on finite subcomplexes to a full straight realization $f$ of $(T,\Delta)$ on $\Omega$ with $f(v_0)=p$.
Along the same subsequence $f_n^{-1}\to f^{-1}$ uniformly on compact subsets of $\Omega$ in the metric pulled back by $f_1$.
\item For each finite subcomplex $P$, all sufficiently late $f_n(P)$ lie in $\Omega$, with distances to $\partial\Omega$ and $\partial\Omega_n$, face angles, edge lengths and face areas bounded uniformly away from zero.
\item For each $K\Subset\Omega$, one finite subcomplex contains $f_n^{-1}(K)$ for all sufficiently large $n$.
\end{enumerate}
\end{theorem}

\begin{proof}
\emph{Sites in a ball.}
Lemmas~\ref{lem:source-circumdisks} and~\ref{lem:actual-incidence} give incidence patterns with locally finite kites filling $\Omega_n$.
Thus $\mathcal D$ is VEL-hyperbolic by Theorem~\ref{thm:source-type}, and flatness bounds dual face degrees by $2\pi/\eta$.

Let $B$ be an open ball with $\overline{2B}\subset\Omega$.
Suppose $f_n(v)\in B$ eventually for some fixed vertex $v$, so the clipped star of any face at $v$ meets $B$.
Since $\overline{2B}\subset\Omega_n$ eventually, Lemma~\ref{lem:finite-cell-capture} gives finitely many fixed faces whose clipped stars cover $B$ for all large $n$.
Each clipped star lies in its strictly empty circumdisk, so only vertices of these faces can map into $B$.

\emph{Scale at the anchor.}
Write $\rho_F^{(n)}$ for the circumradius of $f_n(F)$. Fix a face $F_0\ni v_0$ and put $\rho_n=\rho_{F_0}^{(n)}$.
Given finitely many faces, join them and their neighbors to $F_0$ by fixed dual paths.
As $\Delta$ satisfies \eqref{eq:intro:flat-excess}--\eqref{eq:intro:gaps}, the radii along these paths are comparable to $\rho_n$ for all large $n$ by the observation after Lemma~\ref{lem:fixed-ring}.
The disks lie in $B(p_n,C\rho_n)$ since adjacent disks share a site.
On the chosen faces the angle formula $A_{\Delta_e^{(n)}}$ and positivity of the limiting labels keep the angles away from $0,\pi$.

Fix $r>0$ with $\overline B(p,2r)\subset\Omega$.
As $p_n\to p$, the anchor eventually lies in $B(p,r)$, so the clipped stars of finitely many fixed faces cover this ball for all large $n$.
These stars lie in $B(p_n,C\rho_n)$, so $r\le C\rho_n$.
For the upper bound, each face at $v_0$ has altitude $2\rho_F^{(n)}\sin\alpha_1\sin\alpha_2\gtrsim\rho_n$ from $p_n$, where $\alpha_1,\alpha_2$ are the other angles.
Thus the complete fan contains $B(p_n,c_0\rho_n)$.
If $\rho_n\to\infty$ along a subsequence, the corresponding domains would have kernel $\C$, contradicting $\Omega\ne\C$.

\emph{The limit fills the kernel.}
On each finite subcomplex these estimates bound vertex images and keep edge lengths and areas away from zero.
A diagonal subsequence converges locally uniformly to a PL map $f$ with $f(v_0)=p$, the prescribed labels and complete positive fans.
The \hyperref[par:cell-embedding]{embedding observation} gives injectivity.
By the \hyperref[par:winding]{winding number argument}, every compact subset of $f(|T|)$ eventually lies in $\Omega_n$. The kernel condition on this subsequence therefore gives $f(|T|)\subset\Omega$.

For the reverse inclusion take an open ball $B$ with $\overline{2B}\subset\Omega$ and suppose $f(v)\in B$.
Since $f_n(v)\in B$ eventually, the clipped star argument puts all $w$ with $f_n(w)\in B$ in one finite set for large $n$.
Each $w$ with $f(w)\in B$ belongs to this set since eventually $f_n(w)\in B$.
Thus the sites are locally finite throughout $\Omega$.
Every escaping dual path has infinite exterior angle sum by \eqref{eq:intro:gaps}, so Proposition~\ref{prop:plane-incidence-straightening} gives fullness.

\emph{Inverse images.} For compact $K\subset\Omega$ the same winding argument now puts $f^{-1}(K)$ and all late $f_n^{-1}(K)$ in a fixed finite subcomplex $P$ along this subsequence.
Since $\sup_K|f\circ f_n^{-1}-\mathrm{id}|\le\sup_P|f-f_n|\to0$, uniform continuity of $f^{-1}$ on $f(P)$ gives uniform inverse convergence on $K$.

If (ii) failed for a finite $P$, we could pass to a subsequence on which $f_n(P)\not\subset\Omega$ throughout or one of the listed quantities tends to zero.
Pass to a further subsequence as in (i). A small closed neighborhood of $f(P)$ in $\Omega$ eventually lies in $\Omega_n$.
Uniform convergence on $P$ puts $f_n(P)$ inside $\Omega$ and bounds both boundary distances away from zero. Nondegeneracy gives the other bounds, a contradiction.
If (iii) failed for some $K\Subset\Omega$, an increasing exhaustion by finite subcomplexes $P_j$ would give $n_j\uparrow\infty$ with $f_{n_j}^{-1}(K)\not\subset P_j$.
On a further subsequence the winding argument for $\overline K$ puts these preimages in a fixed finite subcomplex, a contradiction.
\end{proof}

\begin{proof}[Proof of Theorem~\ref{thm:existence}]
Necessity follows from Lemma~\ref{lem:realization-consequences} and Theorem~\ref{thm:source-type}.
Conversely, Theorem~\ref{thm:intrinsic-disk-criterion} gives a realization on $\C$ in (i) and on $\U$ in (ii).
Similarities give every plane frame.

In case (ii), fix $v_0v_1,p$ as in the statement and take a Riemann map $\phi:\U\to H$ with $\phi(0)=p$, $\phi'(0)>0$.
Choose $0<r_n<1$ increasing to one, so $(\phi(r_n\U),p)\to(H,p)$ in the pointed kernel sense.
For each $n$, Section~\ref{sec:index} applied to $\Phi_n(z)=\phi(r_n z)$ gives a compact connected family $\mathcal F_n$ of realizations on $\phi(r_n\U)$ anchored at $p$ and realizing all directions.
To preserve connectedness we take a limit of entire families.
By Theorem~\ref{thm:anchored-compactness}, every sequence $f_j\in\mathcal F_{n_j}$ with $n_j\to\infty$ has a subsequence converging to a full realization on $H$ anchored at $p$.
Since each $\mathcal F_n$ is compact, $\bigcup_n\mathcal F_n$ thus has compact closure in $\C^{V(T)}$.
In any compatible metric a subsequence of the $\mathcal F_n$ converges in Hausdorff distance to a compact connected family on $H$.
The direction map is continuous on this closure since the marked edge stays nondegenerate. Thus the limit family realizes every direction.
Theorem~\ref{thm:anchored-compactness} with constant target $H$ gives compactness of the whole anchored space.
\end{proof}

\phantomsection\label{par:orbit-count}\emph{Directions at an anchor.}
For nonround $\Omega$, sending $p\in\Omega$ to infinity conjugates its stabilizer in $G_\Omega^\pm$ to similarities preserving the compact image of $S^2\setminus\Omega$.
This image has positive diameter, so the similarities are isometries fixing the center of its smallest enclosing disk.
An infinite stabilizer would contain a dense group of rotations about that center.
The compact set meets the enclosing circle, hence would contain it and, by connectedness of its complement, the entire disk, contradicting nonroundness.
Thus only finitely many symmetries send a given site to $p$.
A countable site set has at most countably many images containing $p$, each giving at most countably many directions from $p$.

\begin{proof}[Proof of Corollary~\ref{thm:nonuniqueness}]
Corollary~\ref{cor:complete-flat-realizations} gives plane rigidity, and Proposition~\ref{prop:disk-rigidity} with half-plane transport gives round rigidity.
For nonround $\Omega$ each $G_\Omega^\pm$-orbit of site sets accounts for at most countably many \hyperref[par:orbit-count]{directions at $p$}.
Theorem~\ref{thm:existence} gives all directions, hence at least continuum many orbits. There are at most that many since $V(T)$ is countable.
\end{proof}

Distinct orbits give nonproportional pullback metrics even after simplicial relabeling.
Indeed, face similarities of the same orientation sign agreeing on shared edges coincide.

\section{A triangular carrier obstruction}\label{sec:obstruction}

The triangulation in Theorem~\ref{thm:nonexistence} admits an exhaustion by disks with three edges on each rim.
Whatever the labels, these rims bound nested triangles in every full realization.

\begin{lemma}\label{lem:triangular-exhaustion}
Suppose $T$ has an exhaustion by finite closed subcomplexes $P_n\subset\Int P_{n+1}$, each a disk with at most $k$ boundary edges.
Then the primal and dual graphs are VEL-parabolic.
For any labeling and any carrier $\Omega$, $\partial\Omega\cap\C$ lies on at most $k$ lines, excluding Euclidean disks as carriers.
For bounded $\Omega$ the boundary is the image of a closed polygonal path of at most $k$ segments, allowing collapse and repetition.
If every rim bounds a convex polygon in the realization, $\Omega$ is an intersection of at most $k$ open half-planes.
For $k=3$ this holds in every realization, giving a triangle if bounded.
\end{lemma}
\begin{proof}
Use the rim vertices as primal separators and the exterior triangles across the rim edges as dual separators.
The separators are disjoint in each graph since no triangle has edges on disjoint rims.
Each has at most $k$ vertices, so weight $1/(n+1)$ on separator $n$ gives finite squared mass. Every escaping path has infinite length since it meets all late separators.

For a full realization $f$ on $\Omega$ put $K_n=f(P_n)$.
Then $\dist(x,\partial K_n)=\dist(x,K_n)\downarrow0$ for each finite $x\in\partial\Omega$.
Conversely, finite limits of points on successive rims lie on $\partial\Omega$ since the interiors exhaust $\Omega$.
Pass to rims with a fixed number $m\le k$ of sides.
If $\Omega$ is bounded, we may also assume the ordered vertices converge.
Linear interpolation then gives uniform convergence to a polygonal path with image $\partial\Omega$.

To include unbounded carriers, write the lines containing the sides as $u_{n,j}\cdot x=d_{n,j}$ with outward unit normals.
Pass to a subsequence with $u_{n,j}\to u_j$ and $d_{n,j}\to d_j\in[-\infty,\infty]$ for each $j$.
Every finite $x\in\partial\Omega$ is approached along a subsequence by sides of one index $j$, so $u_j\cdot x=d_j$ is finite.
For convex rims a ball about each $x\in\Omega$ lies in all late polygons, giving $u_j\cdot x<d_j$ for every $j$.
Conversely, these inequalities put $x$ inside all late polygons of the subsequence, hence in $\Omega$.
Inequalities with $d_j=+\infty$ are vacuous. Three-edge rims are convex.
\end{proof}

\begin{proof}[Proof of Theorem~\ref{thm:nonexistence}]
By Lemma~\ref{lem:triangular-exhaustion} it suffices to construct a bounded-degree example with triangular rims and the stated angle bounds.

\emph{Construction.} Let $q_0,q_1,q_2$ be the corners, in counterclockwise order, of the open equilateral triangle $\Omega_0$ of side one.
At $q_i$ take orthonormal axes along the inward bisector and its clockwise normal.
Let $C_s$ be the closed triangle joining the level-$s$ points $(s,0)$ on the bisectors.
For small $t_0>0$ put $t_n=t_0 2^{-n}$ for $n\ge0$.
In each band between $C_{t_n}$ and $C_{t_{n+1}}$ insert a hexagon with three short sides.
Write $t=t_n$, $m=3t/4$, $w_i=a_it^4$ with $(a_0,a_1,a_2)=(1,2,3)$, and put
\begin{equation*}
 A_i=(t,0),\quad O_i=(t/2,0),\quad Q_i=(m+w_i,0),\quad
 B_i^\pm=(m-w_i/2,\pm\sqrt3 w_i/2).
\end{equation*}
Between rims at distance $\asymp t$, the pairs $B_i^-,B_i^+$ form a convex hexagon with turns tending to $\pi/3$. Its long sides lie within $O(t^4)$ of those of $C_m$, so its boundary lies strictly between the rims.

Join $A_i,O_i$ to both $B_i^\pm$ and subdivide $[A_i,B_i^-,B_i^+]$ by joining its vertices to $Q_i$, which lies inside since $m+w_i<t$.
Without $Q_i$, both angles opposite $B_i^-B_i^+$ would tend to zero.

Along $q_iq_j$, $j=i+1\pmod3$, two quadrilaterals remain. Their common side $B_i^+B_j^-$ lies opposite $A_iA_j$ in one and $O_iO_j$ in the other.
At $w_i=w_j=0$ both are convex trapezoids with consecutive edge determinants of magnitude $\asymp t$, so the $O(t^4)$ offsets preserve convexity.
Equal offsets would give isosceles trapezoids and $\Delta_e=\pi$ on either diagonal.
In each quadrilateral join the $B$-site with larger offset to the opposite rim vertex (Figure~\ref{fig:triangular-microcells}(b)).
Each band has 24 triangles, four per corner and four per side. With the central triangle $C_{t_0}$ these bands triangulate $\Omega_0$ locally finitely.

\begin{figure}[!htbp]
\centering
\includegraphics[clip]{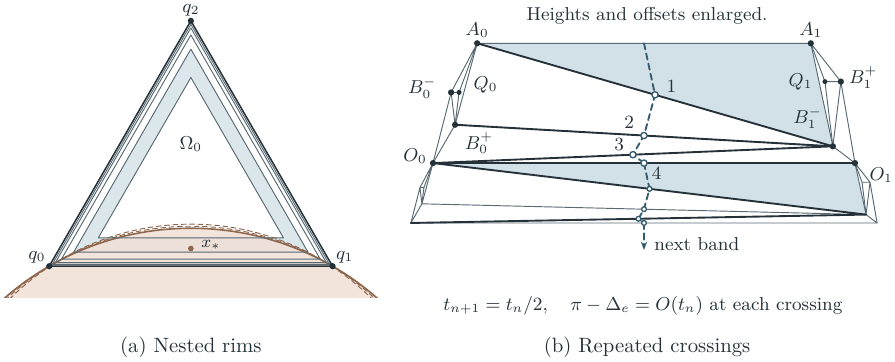}
\caption{Triangular rims, circumdisks and repeated crossings.}
\label{fig:triangular-microcells}
\end{figure}

\emph{Angles.} Since $Q_iB_i^-B_i^+$ is equilateral, symmetry gives two further angles of $5\pi/6$ at $Q_i$.
At $A_i,O_i$ the short edges make angles $O(t^3)$ with the bisector line and the long edges make angles $O(t)$ with the corresponding side of $\Omega_0$.
The angle sums on $A_iQ_i,Q_iB_i^\pm,B_i^+B_i^-$ are $\pi/3+O(t^3)$, and those on $A_iB_i^\pm,O_iB_i^\pm$ are respectively $5\pi/6+O(t),\pi/2+O(t)$.
Each side of the central triangle has sum $\pi/2+O(t_0)$.
On the remaining rim edges, long hexagon sides and diagonals, the inward and outward bisectors give opposite angles $\pi/6+O(t)$ and $5\pi/6+O(t)$.
Here $\Delta_e=\pi+O(t)$ leaves the sign of $\pi-\Delta_e$ undetermined.

\emph{Circle powers.} Work along one side with $q_i=(0,0)$ and $q_j=(1,0)$.
The offsets move the level-$m$ points on the bisectors vertically down to
$B_i^+=(\sqrt3 m/2,m/2-w_i)$ and $B_j^-=(1-\sqrt3 m/2,m/2-w_j)$.
The circle with power
$P_u(x,y)=x^2+y^2-x+(\sqrt3-4u)y+u^2$
has center $(1/2,2u-\sqrt3/2)$ and power $(s-u)^2$ at level $s$ on either bisector.

For a rim edge at level $u$, both endpoint powers vanish. The opposite sites come from levels $3u/4$ and $3u/2$, the latter replaced on the central triangle by its third vertex of limiting power $2$.
For a long hexagon side take $u=m$, with opposite levels $4u/3,2u/3$.
Add an affine function of $x$ to $P_u$ so that the corrected power vanishes at both shifted endpoints.
The coefficients are $O(u^4)$ since the endpoint powers are $O(u^4)$ and the horizontal separation stays bounded below.
In both cases the opposite sites have powers at least $u^2/16-O(u^4)>0$.
The opposite angles are smaller than the corresponding inscribed angles, which sum to $\pi$. Thus $\Delta_e<\pi$.

For the diagonals use the respective rim levels $u=t,t/2$.
The circle through both rim vertices and the lower $B$-site (larger offset) has power $P_u+\lambda(y-u/2)$.
At the lower site $P_u=O(t^2)$ and $|y-u/2|\asymp t$, so $\lambda=O(t)$.
The center lies on $x=1/2$ and tends to $(1/2,-\sqrt3/2)$.
The higher $B$-site lies outside the circle, being equally far horizontally and farther vertically from the center. Thus $\Delta_e<\pi$ on the chosen diagonal.

For small $t_0$, $\Delta_e\in[\pi/6,\pi)$ with diagonal sums tending to $\pi$.
Lemma~\ref{lem:realization-consequences} gives \eqref{eq:intro:flat-excess}.
At most two bands and the central triangle meet each site, so bounded degree and primal VEL-parabolicity give recurrence \cite[Theorems~2.6 and~8.1]{HS1995}.
\end{proof}

\emph{Circumdisks and escape.}
The corner triangles have angles at most $5\pi/6$, and the other band triangles have limiting angles $0,\pi/6,5\pi/6$.
Thus all face angles are below $11\pi/12$ for small $t_0$.
Convexity gives strict emptiness as in the proof of Lemma~\ref{lem:convex-boundary}, yet both equivalent conditions of Lemma~\ref{lem:source-circumdisks} fail.
In coordinates with $q_0=(0,0)$ and $q_1=(1,0)$, the circumdisks of the shaded faces $[A_0,A_1,B_1^-]$ tend to the unit disk centered at $(1/2,-\sqrt3/2)$.
Since $\sqrt3/2+1/16<1$, all sufficiently late disks cross $q_0q_1$ and contain $x_*=(1/2,1/16)\in\Omega_0$, violating local finiteness (Figure~\ref{fig:triangular-microcells}(a)).
In each band follow the dual path across $A_0B_1^-,B_0^+B_1^-,O_0B_1^-,O_0O_1$ in order, entering the next band across the last edge (Figure~\ref{fig:triangular-microcells}(b)).
This path escapes with finite exterior angle sum since each band contributes $O(t_n)$ and $\sum_n t_n<\infty$.

\section{Ideal boundaries and accumulation sets}\label{sec:ideal-hulls}

In Theorem~\ref{thm:prescribed-ideal-accumulation}, $A$ is the nonisolated part of the ideal trace.
The angle bound forces the projected faces to fill $S^2\setminus A$, the carrier in Theorem~\ref{thm:existence}. The sites accumulate exactly on $\partial A$.

\subsection{Projection in arbitrary dimension}\label{sec:projection}

For $d\ge2$ put $s=|z|^2+t^2$ in upper half-space, with $z\in\R^d$ and height $t>0$,
allowing $t=0$ at finite ideal points.
The projective map $(z,s)\mapsto(2z,s-1)/(s+1)$ to the Klein ball takes vertical rays to chords ending at $\infty$.
Projection from $\infty$ is therefore $(z,s)\mapsto z$ (Figure~\ref{fig:ideal-trace}).

\phantomsection\label{par:convex-extension}\emph{Convex extension.}
Suppose Euclidean $d$-simplices with vertex set $Z$ triangulate an open set $H\subset\R^d$ and their open circumballs lie in $H\setminus Z$.
For each simplex $F$ with circumcenter $c_F$ and radius $\rho_F$, put
\begin{equation*}
 L_F(z)=|z|^2+\rho_F^2-|z-c_F|^2,\qquad
 U(z)=\max\{|z|^2,\sup_F L_F(z)\}.
\end{equation*}
Off $H$, $U(z)=|z|^2$ by containment.
At every vertex of $F$, emptiness gives $L_F\ge L_G$ for every $G$, hence throughout $F$ by interpolation.
Writing $z=\sum_j\lambda_jp_j$ in barycentric coordinates on $F$ gives
$U(z)=L_F(z)=|z|^2+\sum_j\lambda_j|p_j-z|^2$.
Since $U$ is finite and convex, it is continuous.
As $z\in H$ tends to a finite boundary point, $\min_j|p_j-z|^2\le U(z)-|z|^2\to0$, so a nearest vertex of its simplex tends to the same point.

\begin{figure}[!htbp]
\centering
\includegraphics[clip,scale=.95]{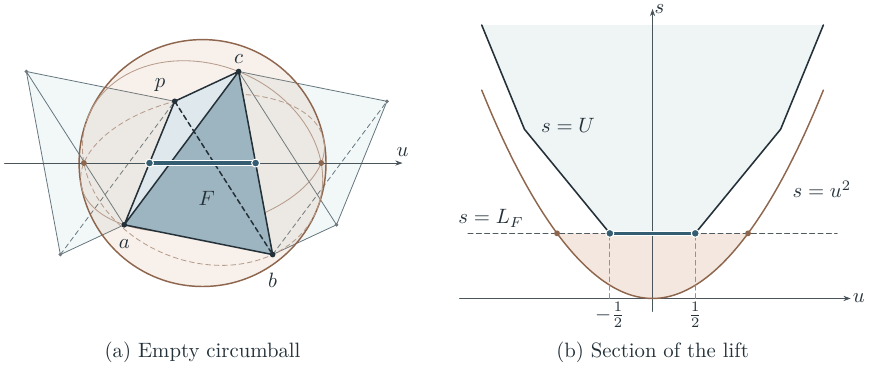}
\caption{A tetrahedron, its empty circumball and a section of the lift.}
\label{fig:ideal-section}
\end{figure}

Along the diameter in Figure~\ref{fig:ideal-section}, the interval where $L_F\ge u^2$ strictly contains the segment where $U=L_F$.

\begin{proposition}\label{prop:ideal-projection}
Let $A\subsetneq S^d$ be compact with $\infty\in A$ and put $\Omega=S^d\setminus A$.
Let $K$ be a closed convex body in the closed Klein ball whose ideal trace has nonisolated part $A$ and isolated points $Z$.
Suppose $(\partial K\cap\mathbb H^{d+1})\cup Z$ has a locally finite triangulation by closed exposed ideal $d$-simplices with vertex set $Z$ and exterior dihedral angles at least $\eta>0$.

The projected facets form a locally finite triangulation of $\Omega$ by Euclidean $d$-simplices whose closed circumballs lie in $\Omega$ and contain no sites other than their own vertices.
Conversely, any locally finite triangulation of this kind with angles at least $\eta$ between the outward normals of adjacent circumspheres at a common vertex gives such a body by taking the Klein convex hull of its sites and $A$.
The constructions are inverse, and the angle between the normals equals the exterior dihedral angle.
Moreover, $\operatorname{acc} Z=\partial A$, and no supporting hyperplane meeting $\mathbb H^{d+1}$ contains a point of $A$.
\end{proposition}

\begin{proof}
\emph{Lifting.} Let $Z$ be the Euclidean vertex set.
By local finiteness $A\cup Z$ is compact.
The \hyperref[par:convex-extension]{convex extension} $U$ equals $L_F$ on each simplex $F$ and $|z|^2$ off $\Omega$.
By the barycentric estimate above, every finite boundary point of $\Omega$ is a limit of sites.
Since the simplices fill $\Omega$, $Z$ is unbounded exactly when $\Omega$ is.
Thus $\operatorname{acc} Z=\partial A$ on $S^d$.

By affine interpolation the graph of $U$ lies in the Klein hull of $A\cup Z$.
Joining this graph to $\infty$ fills the epigraph $\{s\ge U(z)\}$. Its closure in the Klein ball is convex and contains $A\cup Z$.
Thus the closure equals the hull.
Strict convexity of the ball gives the ideal trace $A\cup Z$.
The graph over $\Omega\setminus Z$ is the entire hyperbolic boundary.
Since each plane $s=L_F(z)$ meets the ideal trace only at the vertices of $F$, it exposes exactly the lifted simplex.

\emph{Projection.} Conversely, no facet plane contains $\infty$, since the exposed simplex would then contain an extra ideal point.
Each facet therefore projects to a nondegenerate simplex $F$. Its plane $s=L_F(z)$ supports $K$ from below since $\infty\in K$.
The closed circumball $\{L_F\ge |z|^2\}$ misses $A$ and all other sites. Support excludes them from the open ball and exposure from its boundary.

In upper half-space $K$ lies outside the open ball $|z-c_F|^2+t^2<\rho_F^2$, so the outward Euclidean unit normal along the facet is $(c_F-z,-t)/\rho_F$.
At a shared ideal vertex the two normals tend to the negatives of the outward circumsphere normals.
By conformality the circumsphere normals make the exterior dihedral angle in both constructions.

Let $D$ be the projection of $K\setminus\{\infty\}$.
Each nonempty vertical fiber is a closed upward ray beginning at an ideal point or on a facet.
Since no facet is vertical, all higher points are interior to $K$ and $D$ is open.
By convexity of $K$, $D$ is convex and the minimum $s_0(z)$ of $s$ on each fiber is continuous and convex on $D$.
The closed facets form the graph of $s_0$ over $D\setminus A$, so they project to a locally finite triangulation there.

\emph{Fullness.} Suppose $D\ne\R^d$ and choose $x\in\partial D$ nearest to a fixed interior point.
All supporting planes at $x$ touch the same inscribed ball, so the outer unit normal $u$ is unique.
Since $A\setminus\{\infty\}$ is closed in $\R^d$ and lies in $D$, we can approach $x$ by interior points of projected simplices.
The segments from these points to $x\notin D$ leave their simplices arbitrarily near $x$. On the simplex boundaries choose $z_j\to x$ in the relative interiors of ridges.
Since $d\ge2$, none is a vertex, so the lifts $(z_j,t_j)$ have $t_j>0$. Closedness of $K$ and $x\notin D$ force $t_j\to\infty$.

For either incident facet let $c_j$ be the circumcenter of its projection.
The supporting plane has slope $2c_j$, so
$s_0(y)\ge s_0(z_j)+2c_j\cdot(y-z_j)$ for $y\in D$.
Since $s_0(z_j)=|z_j|^2+t_j^2\to\infty$, one fixed $y$ gives $|c_j|\to\infty$ and $t_j^2=O(|c_j|)$.
For arbitrary $y\in D$, drop $s_0(z_j)$ and divide by $|c_j|$. Each limit of $c_j/|c_j|$ is an outer unit normal at $x$, hence equals $u$.
As $t_j=o(|c_j|)$, both facet normals tend to $(u,0)$, contrary to the angle bound.
Thus $D=\R^d$. The fiber minimum is $L_F$ on $F$ and $|z|^2$ off $\Omega$, so $s_0=U$ and the fibers recover the lifted body.

Any point of $A$ can serve as $\infty$. A supporting hyperplane through it meeting $\mathbb H^{d+1}$ would be vertical, confining the projection to a half-space.
\end{proof}

\subsection{Marked bodies and their ideal vertices}

\begin{proof}[Proof of Theorem~\ref{thm:prescribed-ideal-accumulation}]
By Proposition~\ref{prop:ideal-projection}, the projected facets triangulate $\Omega$ with strictly empty circumdisks.
Each covered arc therefore misses the third site, so the \hyperref[par:covered-chords]{shared chord calculation} gives opposite-angle sums $\Delta_e$.
Extending the projected marking affinely gives $f$.
Conversely, Lemma~\ref{lem:source-circumdisks} gives containment and strict emptiness, and the same calculation yields exterior dihedral angles $\pi-\Delta_e$.
The proposition gives the stated inverse and $\operatorname{acc}Z_f=\partial A$.
By strict convexity of the ball, $\overline{\conv Z_f}\cap S^2=\overline{Z_f}=Z_f\cup\partial A$.
Thus $K_f=\overline{\conv Z_f}$ exactly when $A=\partial A$, or equivalently $\Int A=\varnothing$.
Since $\Omega$ is simply connected exactly when both $\Omega$ and $A$ are connected, Theorem~\ref{thm:existence} gives the existence criterion.

\emph{Compactness.} In case (ii) of Theorem~\ref{thm:existence} the realizations anchored at $p$ form a compact space.
For $f_n\to f$ in this space, affine interpolation gives locally uniform convergence.
By the \hyperref[par:winding]{winding number argument}, outside any given neighborhood of $A$ the sites of $f$ and all late $f_n$ come from a common finite set of vertices.
Thus $E_{f_n}\to E_f$ in Hausdorff distance, where $E_f=A\cup Z_f$.
Taking convex hulls cannot increase this distance.

Suppose a compact subset of $\mathbb H^3$ meets the supporting planes of pairwise distinct faces $F_n$ in $K_{f_n}$ for anchored realizations $f_n$.
Pass to a subsequence on which $f_n$, chosen points of intersection and the outward unit normals in Klein coordinates converge.
The limiting plane meets $\mathbb H^3$ and by Hausdorff convergence supports the limiting body.
By local finiteness the vertices of $F_n$ escape every finite set.
Any limit of their ideal positions lies on this plane and, by the winding argument, in $A$, contradicting Proposition~\ref{prop:ideal-projection}.

\emph{Congruence.} A congruence from $K_f$ to $K_g$ preserves $A$ and sends $Z_f$ to $Z_g$.
Conversely, any $M\in G_\Omega^\pm$ sending $Z_f$ to $Z_g$ extends to such a congruence.
Suppose $\Omega$ is nonround.
By the \hyperref[par:orbit-count]{count of directions at an anchor}, each congruence class gives at most countably many anchored hulls and edge directions.
The compact connected family in Theorem~\ref{thm:existence} realizes every direction, so its continuous image under $f\mapsto K_f$ is nondegenerate.
Hausdorff distances from any member of this image fill a nondegenerate interval starting at zero.
Each relative neighborhood therefore contains continuum many bodies and meets continuum many congruence classes.
\end{proof}

\begin{proof}[Proof of Corollary~\ref{cor:ideal-accumulation}]
By Theorem~\ref{thm:prescribed-ideal-accumulation}, $\Gamma=\partial A=\partial_{S^2}\Omega$ and $S^2\setminus\Gamma=\Omega\sqcup\Int A$.
Thus $\Omega=\Omega_p$ since $p\in\Omega$.
To see that $\Gamma$ is connected, take a homeomorphism $h:\U\to\Omega$.
The spherical closures of $h(\{r<|z|<1\})$ are nested continua with intersection $\Gamma$ as $r\uparrow1$, since $h$ and $h^{-1}$ take compact sets to compact sets.

Conversely, assume the stated condition on $\Gamma$ and put $A=S^2\setminus\Omega_p$.
Every other component of $S^2\setminus\Gamma$ has nonempty boundary in the continuum $\Gamma$, so $A$ is connected.
If $\Gamma$ is a singleton, $A=\Gamma$. In the disk case $\partial A=\partial_{S^2}\Omega_p=\Gamma$ by hypothesis.
Theorems~\ref{thm:existence} and~\ref{thm:prescribed-ideal-accumulation} give a body with anchor $p$.

Since $\infty\in\Gamma$, the carrier is the plane for a singleton, a half-plane for a circle and nonround otherwise.
Corollary~\ref{thm:nonuniqueness} and the congruence criterion give the count.

Finally $S^2\setminus\Gamma$ is connected exactly when $\Int A=\varnothing$, equivalently $K=\overline{\conv Z}$ by Theorem~\ref{thm:prescribed-ideal-accumulation}. Then $A=\Gamma$, giving the stated continua. Circles separate $S^2$ and so are excluded.
\end{proof}

\medskip
\noindent\textbf{Acknowledgments.}
We thank Huabin Ge for suggesting that we study Rivin's conjecture and for sharing his ideas on how to approach it.
The first author acknowledges support from the National Natural Science Foundation of China (Grant Nos.~12341102, 12122119, and 12525103). The Third author acknowledges support from the National Natural Science Foundation of China (Grant Nos. 12601110 and 12531001).

\smallskip
\noindent\textbf{Use of AI.}
The authors directed this research and used AI to prepare the figures, develop and test the arguments, and prepare the manuscript.

\bigskip

\noindent
Rongyuan Du, \texttt{dry@ruc.edu.cn}

\noindent
\textit{School of Mathematics, Renmin University of China,
Beijing 100872, P. R. China}

\bigskip

\noindent
Chang Li, \texttt{chang\_li@ruc.edu.cn}

\noindent
\textit{School of Mathematics, Renmin University of China,
Beijing 100872, P. R. China}

\bigskip

\noindent
Hao Yu, \texttt{yoho@ruc.edu.cn}

\noindent
\textit{School of Mathematics, Renmin University of China,
Beijing 100872, P. R. China}


\begin{thebibliography}{18}

\bibitem{AB1960}
L.~Ahlfors and L.~Bers,
\href{https://doi.org/10.2307/1970141}{\emph{Riemann's mapping theorem for variable metrics}},
Ann. of Math. (2) \textbf{72} (1960), no.~2, 385--404.


\bibitem{BS2004}
A.~I.~Bobenko and B.~A.~Springborn,
\href{https://doi.org/10.1090/S0002-9947-03-03239-2}{\emph{Variational principles for circle patterns and Koebe's theorem}},
Trans. Amer. Math. Soc. \textbf{356} (2004), no.~2, 659--689.


\bibitem{Brezis2002}
H.~Brezis,
\href{https://doi.org/10.1070/RM2002v057n04ABEH000533}{\emph{How to recognize constant functions. Connections with Sobolev spaces}},
Russian Math. Surveys \textbf{57} (2002), no.~4, 693--708.

\bibitem{Bucking2019}
U.~B\"ucking,
\href{https://doi.org/10.1007/s00454-018-0022-0}{\emph{On rigidity and convergence of circle patterns}},
Discrete Comput. Geom. \textbf{61} (2019), no.~2, 380--420.
Author version: \href{https://arxiv.org/abs/1605.01176v2}{arXiv:1605.01176v2}.

\bibitem{Davis2008}
M.~W.~Davis,
\emph{The Geometry and Topology of Coxeter Groups},
London Mathematical Society Monographs Series, vol.~32, Princeton University Press, Princeton, NJ, 2008.

\bibitem{FOT2011}
M.~Fukushima, Y.~Oshima and M.~Takeda,
\emph{Dirichlet Forms and Symmetric Markov Processes},
2nd revised and extended ed., De Gruyter Studies in Mathematics, vol.~19,
Walter de Gruyter, Berlin, 2011.

\bibitem{GHYZ2025}
H.~Ge, B.~Hua, H.~Yu and P.~Zhou,
\emph{Characterization of infinite ideal polyhedra in hyperbolic 3-space via combinatorial Ricci flow},
\href{https://arxiv.org/abs/2506.05036v1}{arXiv:2506.05036v1}, 2025.

\bibitem{GJYZ2026v2}
H.~Ge, L.~Jia, H.~Yu and P.~Zhou,
\emph{Characterizations of infinite circle patterns and convex polyhedra in hyperbolic 3-space},
\href{https://arxiv.org/abs/2511.09368v2}{arXiv:2511.09368v2}, 2026.

\bibitem{GYZ2026v5}
H.~Ge, H.~Yu and P.~Zhou,
\emph{Infinite ideal polyhedra in hyperbolic 3-space: existence and rigidity},
\href{https://arxiv.org/abs/2506.19528v5}{arXiv:2506.19528v5}, 2026.

\bibitem{He1999}
Z.-X.~He,
\href{https://doi.org/10.2307/121018}{\emph{Rigidity of infinite disk patterns}},
Ann. of Math. (2) \textbf{149} (1999), no.~1, 1--33.


\bibitem{HSInverse1995}
Z.-X.~He and O.~Schramm,
\href{https://doi.org/10.2140/pjm.1995.171.157}{\emph{The inverse Riemann mapping theorem for relative circle domains}},
Pacific J. Math. \textbf{171} (1995), no.~1, 157--165.

\bibitem{HS1995}
Z.-X.~He and O.~Schramm,
\href{https://doi.org/10.1007/BF02570699}{\emph{Hyperbolic and parabolic packings}},
Discrete Comput. Geom. \textbf{14} (1995), 123--149.


\bibitem{Lam2026}
W.~Y.~Lam,
\emph{Infinite circle patterns in the Weil--Petersson class},
\href{https://arxiv.org/abs/2603.09639v2}{arXiv:2603.09639v2}, 2026.

\bibitem{LeraySchauder1934}
J.~Leray and J.~Schauder,
\href{https://doi.org/10.24033/asens.836}{\emph{Topologie et \'equations fonctionnelles}},
Ann. Sci. \'Ecole Norm. Sup. (3) \textbf{51} (1934), 45--78.


\bibitem{Mawhin1999}
J.~Mawhin,
\href{https://doi.org/10.12775/TMNA.1999.029}{\emph{Leray--Schauder degree: a half century of extensions and applications}},
Topol. Methods Nonlinear Anal. \textbf{14} (1999), no.~2, 195--228.

\bibitem{Mori1956}
A.~Mori,
\href{https://doi.org/10.2969/jmsj/00820156}{\emph{On an absolute constant in the theory of quasi-conformal mappings}},
J. Math. Soc. Japan \textbf{8} (1956), no.~2, 156--166.

\bibitem{Rivin1994}
I.~Rivin,
\href{https://doi.org/10.2307/2118572}{\emph{Euclidean structures on simplicial surfaces and hyperbolic volume}},
Ann. of Math. (2) \textbf{139} (1994), no.~3, 553--580.

\bibitem{Rivin1996}
I.~Rivin,
\href{https://doi.org/10.2307/2118652}{\emph{A characterization of ideal polyhedra in hyperbolic \(3\)-space}},
Ann. of Math. (2) \textbf{143} (1996), no.~1, 51--70.


\bibitem{Rivin2003}
I.~Rivin,
\href{https://doi.org/10.1016/S0196-8858(03)00093-9}{\emph{Combinatorial optimization in geometry}},
Adv. in Appl. Math. \textbf{31} (2003), no.~1, 242--271.


\end{thebibliography}
\end{document}